\documentclass{amsart}
\usepackage[margin=1in]{geometry}

\usepackage{lipsum}
\usepackage{amssymb}      
\usepackage{amsmath}      
\usepackage{mathtools}
\usepackage{amsbsy}
\usepackage{latexsym}
\usepackage{ifpdf}        
\usepackage{graphicx}
\usepackage{epstopdf}
\usepackage{enumerate}
\usepackage{enumitem}
\usepackage{color}
\usepackage{url}
\usepackage{comment}
\usepackage{caption}
\usepackage{subcaption}
\usepackage{tikz}
\usepackage{booktabs}
\numberwithin{equation}{section}

\usepackage{algorithm}
\usepackage{algpseudocode}

\graphicspath{{./}}
\ifpdf
  \DeclareGraphicsExtensions{.eps,.pdf,.png,.jpg}
\else
  \DeclareGraphicsExtensions{.eps}
\fi

\usepackage[colorlinks=true,linkcolor=blue,citecolor=blue,urlcolor=blue]{hyperref}
\usepackage{bookmark}
\hypersetup{unicode=true}
\usepackage[capitalize,nameinlink]{cleveref}

\theoremstyle{plain}
\newtheorem{theorem}{Theorem}[section]
\newtheorem{lemma}[theorem]{Lemma}
\newtheorem{corollary}[theorem]{Corollary}

\newtheorem{assumption}[theorem]{Assumption}

\theoremstyle{remark}
\newtheorem{remark}[theorem]{Remark}

\crefname{assumption}{Assumption}{Assumptions}
\crefname{claim}{Claim}{Claims}
\crefname{hypothesis}{Hypothesis}{Hypotheses}
\crefname{fact}{Fact}{Facts}

\title[Proximal gradient for entropy-regularized stochastic control]{A proximal gradient algorithm for entropy-regularized stochastic control: a convergence rate analysis}

\author{Winston Yu}
\address{Department of Applied Physics and Applied Mathematics, Columbia University, New York, NY}
\email{wy2436@columbia.edu}
\thanks{W. Yu and Q. Du are supported in part by NSF grant DMS-1937254.}

\author{Qiang Du}
\address{Department of Applied Physics and Applied Mathematics, Columbia University, New York, NY}
\email{qd2125@columbia.edu}

\author{Wenpin Tang}
\address{Department of Industrial Engineering and Operations Research, Columbia University, New York, NY}
\email{wt2319@columbia.edu}
\thanks{W. Tang is supported by NSF CAREER Award DMS-2538791, NSF MFAI Award DMS-2602038 and a Columbia-CityU/HK collaborative project that is supported by InnoHK Initiative, The Government of the HKSAR and the AIFT Lab.}

\def\marginpar#1{\ignorespaces}

\usepackage[square,numbers]{natbib}

\hypersetup{
  pdftitle={Proximal gradient for entropy-regularized stochastic control},
  pdfauthor={Winston Yu, Qiang Du, Wenpin Tang}
}

\date{\today}

\begin{document}

\begin{abstract}
    We propose a proximal gradient method for solving entropy-regularized stochastic control problems, in which the state space has arbitrary dimension and the control may enter the diffusion coefficient nonlinearly. Under a smallness condition on the effect of the control on the diffusion coefficient, on the terminal reward in the finite-horizon case, and for a sufficiently large discount factor, we show that the iterates of the proximal method converge at a superpolynomial rate to the optimal policy. In the finite-horizon case, under a mild assumption on the regularity of the density of the initial condition, we show that the rate of convergence is exponential. Our assumptions concern only the model data, the initial policy, and the step sizes. Finally, we present a numerical experiment that suggests that our assumptions may be stronger than necessary.
\end{abstract}

\keywords{Stochastic control, entropy regularization, rate of convergence, mirror descent, exploratory Hamilton-Jacobi-Bellman equation, proximal gradient.}

\subjclass[2020]{93E35, 60H30, 35Q93}

\maketitle

\tableofcontents

\section{Introduction}

In reinforcement learning (RL), policy gradient algorithms are a popular family of methods \cite{SMSM1999, Kaka01, SLAJ+15} that optimize the policy using the gradient of the objective function with respect to the policy. Because an agent without knowledge of the environment must balance exploration of the environment with exploitation of what it already knows, many algorithms \cite{HZAL18, HTAL17, SAC17} incentivize exploration by adding an entropy regularizer. This raises the question of how quickly such algorithms converge to an optimal policy.

Convergence rates are well studied for discrete-time Markov decision processes. However, for problems naturally formulated in continuous time, discretizing time and then applying the standard discrete-time algorithms performs suboptimally \cite{TBO19, JZ23}. For instance, in the case of applying $Q$-learning to continuous time problems, the $Q$-function converges to the value function as the time mesh is refined, causing its dependence on the action to disappear \cite[Proposition 3]{JZ23}. Following the entropy-regularized continuous-time RL approach of \cite{WZZ20}, a growing body of literature for solving continuous-time RL has emerged \cite{JZ23, JZ22a, JZ22b, TZ24, MWZZ26}. This literature includes actor-critic algorithms \cite{JZ22b}, $q$-learning \cite{JZ23}, as well as an extension to mean-field control \cite{FGLP+25}. Policy gradient algorithms of this kind have also recently been used for fine-tuning diffusion generative models \cite{ZCZT25, GZZ25, ZSYT26}. 

Existing convergence rate analyses typically assume that only the drift coefficient is controlled, or that the control enters the diffusion coefficient linearly. However, these assumptions do not hold in many applications, such as in the uncertain volatility model for options pricing \cite{ALP1995, GH11} or in optimal dynamic risk control \cite{AHT00}. As far as we know, the few works that allow nonlinearly controlled diffusion in the entropy-regularized setting are either restricted to the case where the state space is one-dimensional \cite{MWZ26}, or they can prove a convergence rate only to a neighborhood of the optimal policy $\pi^\ast$ \cite{TWZ25}. Other works, such as \cite{Miao26} require a bounded domain and obtain a convergence rate only in a special one-dimensional case; others such as \cite{FW26, HWZZ26} must make an assumption that holds uniformly over all iterates. This motivates research into methods that provably converge to the optimal policy at a quantitative rate, in the general case of a multidimensional state space and on an unbounded domain, without assumptions on the iterates.

\subsection{Our contributions} Based on the geometry of Gibbs measures and on mirror descent, we propose a proximal gradient algorithm for entropy-regularized stochastic control, which we call the \textit{proximal method} for short (Section \ref{sec:prox_method}), and we prove a convergence rate to $\pi^\ast$. We treat the case of a multidimensional state with controlled diffusion. All of our assumptions are placed on the model data, the initial policy, and the step sizes; none are placed on the iterates. Our results are as follows:
\begin{enumerate}
    \item Convergence (Section \ref{sec:qualitative_convergence}): The value functions $v^n$ of the iterates $\pi^n$ converge to the optimal value function $v^\ast$ (Corollary \ref{corollary:uniqueness_of_holder_limit}), and $\pi^n$ converges to $\pi^\ast$ (Theorem \ref{theorem:full_sequence_convergence_to_optimizer}).

    \item Convergence rates (Section \ref{sec:rates_of_convergence}): Under a Robbins-Monro condition \cite{RM1951}, the KL divergence of $\pi^\ast$ with respect to $\pi^n$, averaged with respect to $\tilde{X}^\ast$, decays at least superpolynomially. Under an additional assumption on the initial law (Assumption \ref{assumption:finite_modulus_of_score}), the convergence rate is at least exponential. We do not expect the superpolynomial rate to be optimal, because other algorithms using the idea of mirror descent achieve exponentially fast convergence (see, for example, the algorithm in \cite{SSZ24}, though their setting differs from ours). Finally, we show that $v^n$ converges pointwise to $v^\ast$, with the same rates of convergence (Corollary \ref{corollary:value_fctn_convergence_rates}).

    \item Experiment (Section \ref{sec:experiments}): We propose a model-free algorithm for implementing the proximal method, and we apply the proposed algorithm to options pricing under uncertain volatility.
\end{enumerate}

As in \cite{TWZ25}, we require a smallness condition on the effect of the control on the diffusion coefficient and for the discount factor to be sufficiently large; in the case of a finite time horizon, we require the terminal reward to be small as well. We use the uniform estimates on $v^n$ resulting from these smallness conditions differently from the analyses of PIA \cite{HWZ24, TWZ25, MWZ26}. Those works showed that the sequence of value functions converges locally uniformly to $v^\ast$, whereas we extract a convergent subsequence of policies and prove that its limit is the optimal policy, though we can show local uniform convergence of the value functions as well. We took this approach because our update scheme produces a more complicated recurrence relation between $v^n$ and $v^{n+1}$ than the relation that PIA produces. We bypassed this difficulty by instead studying the relationship between $\pi^n$ and $\pi^{n+1}$, which was simpler due to our update scheme resembling an exponentially moving average.

\subsection{Literature review}

One of the first works introducing entropy regularization in the continuous-time control context is \cite{WZZ20}, for the purpose of ``encouraging exploration'' in the setting of model uncertainty. \cite{TZZ22} later established the well-posedness of the exploratory Hamilton-Jacobi-Bellman (HJB) PDE and showed that as the temperature $\tau$ approaches $0$, the regularized optimal value function converges locally uniformly to the unregularized optimal value function with a rate upper-bounded by $\mathcal{O}(\tau |\ln \tau|)$. \cite{HWZ24} is one of the first works to prove the convergence of PIA to the optimal value function $v^\ast$. When the diffusion is uncontrolled, \cite{MWZ26} obtains a simpler proof in the infinite- and finite-horizon cases and shows that PIA converges at a superexponential rate. In the special case of a one-dimensional state variable, they show that their method can be extended to the case of a controlled diffusion coefficient, and they remark that the multidimensional case is much more subtle. \cite{TWZ25} studies the entropy-regularized problem with a controlled diffusion coefficient on an infinite time horizon. Under a smallness condition and with a large enough discount factor, they prove that PIA has an exponential convergence rate to a neighborhood of $v^\ast$; when the diffusion coefficient is uncontrolled, they prove that PIA converges exponentially to $v^\ast$. 

In the case without entropy regularization, under the crucial assumption that the diffusion coefficient is uncontrolled, \cite{KSS20} proves that PIA has an exponential rate of convergence using BSDE representations of the value functions; inspired by this proof technique, \cite[Section 3]{TZ24} proves that PIA converges exponentially fast in the entropy-regularized setting. \cite{KSS21} approaches the case of controlled diffusion coefficients by minimizing a perturbed Hamiltonian in every iteration and solving an SDE then a BSDE, though without entropy regularization and assuming that the control enters the diffusion linearly \cite[Assumption 2.1]{KSS21}. In the special case where the domain must be bounded, \cite{Miao26} proves the convergence of PIA in a Sobolev norm in the finite-horizon case, assuming that the controlled part of the diffusion coefficient multiplies an action-independent matrix or that the control is close to linear, and they prove quadratic convergence rates for a special one-dimensional model.

Related to our work is \cite{RSZ23}, which proposes a proximal gradient algorithm for unregularized stochastic control problems. Their proximal step is different from ours, and the running cost must be convex; on the other hand, we require no assumptions on convexity. \cite{DZ25} extends \cite{RSZ23} to SDEs with controlled diffusion but requires that either the running or the terminal cost function is convex. \cite{SSZ24} studies continuous-time mirror descent for an exit-time problem and, under an uncontrolled diffusion coefficient, the effect of entropy annealing on the convergence rate; \cite{KSSZ25} analyzes mirror descent for other regularizers, such as the $\chi^2$ divergence and entropic Wasserstein costs, and proves exponential rates of convergence with regularization and linear rates without it. 

\subsection{Notation}

For $x, y \in \mathbb{R}^d$, $\langle x, y \rangle$ is the Euclidean inner product. We denote $Q = [0, T] \times \mathbb{R}^d$, where $Q = [0, \infty) \times \mathbb{R}^d$ if $T = \infty$. For a function $\phi$ defined on $Q$, $\partial_t \phi$ is its time derivative, and $\nabla \phi$ and $\nabla^2 \phi$ are its gradient and Hessian with respect to the spatial variables only.

Let $(X, \mathcal{F}, m)$ be a measure space, and let $(Y, |\cdot|)$ be a finite-dimensional normed space. For $p \in [1, \infty)$ and a measurable function $f: X \mapsto Y$, we say that $f \in L^p(X, \mathcal{F}, m; Y)$ if $\|f\|_p = \{\int_X |f|_Y^p \ dm\}^{1/p} < \infty$. If $p = \infty$, then $\|f\|_\infty$ is defined as $\inf \{c \geq 0 \colon m(|f|_Y > c) = 0\}$. We might omit $X$, $\mathcal{F}$, or $m$ when clear from context.

As in \cite[Section 8.5]{Krylov_Holder_lectures}, for $\alpha \in (0, 1)$, the parabolic distance $d_\alpha: Q^2 \mapsto [0, \infty)$ is defined as $d_\alpha(t, s, x, y) = |t - s|^{\alpha/2} + |x - y|^\alpha$. Let $Y$ be $\mathbb{R}$, $\mathbb{R}^d$, or $\mathbb{R}^{d \times d}$. For a function $\phi: Q \mapsto Y$, its $C^{\alpha/2, \alpha}(Q; Y)$ seminorm and norm are defined by
\begin{equation*}
    [\phi]_{\alpha/2, \alpha} = \sup_{\substack{(t, x), (s, y) \in Q, \\ (t, x) \neq (s, y)}} \frac{|\phi(t, x) - \phi(s, y)|}{d_\alpha(t, s, x, y)} \text{ and } \|\phi\|_{\alpha/2, \alpha} = \|\phi\|_\infty + [\phi]_{\alpha/2, \alpha},
\end{equation*}
with the $L^\infty$ norm taken with respect to Lebesgue measure. For $Q^\prime \subseteq Q$, $C^0(Q^\prime)$ is the space of bounded continuous functions on $Q^\prime$ equipped with the $\sup$ norm. The $C^{1+\alpha/2, 2+\alpha}(Q)$ norm is defined by
\begin{equation*}\begin{split}
    &\|\phi\|_{1+\alpha/2, 2+\alpha} = \|\phi\|_\infty + \|\nabla \phi\|_\infty + \|\partial_t \phi\|_\infty + \sum_{i, j = 1}^d \|\partial_{ij} \phi\|_\infty + [\phi]_{1+\alpha/2, 2+\alpha},
\end{split}\end{equation*}
where $[\phi]_{1+\alpha/2, 2+\alpha} = [\partial_t \phi]_{\alpha/2, \alpha} + \sum_{i, j = 1}^d [\partial_{ij} \phi]_{\alpha/2, \alpha}$. The spaces $C^{\alpha/2, \alpha}(Q; Y)$ and $C^{1+\alpha/2, 2+\alpha}(Q)$ consist of the functions for which these norms are finite. $C^{2+\alpha}(\mathbb{R}^d; Y)$ is defined in a similar fashion. If $Y$ is clear from context, we might omit it.

For a metric space $E$, $\mathcal{P}(E)$ is the space of Borel probability measures on $E$. $d_{TV}$ denotes the total variation distance. For $\nu, \nu^\prime \in \mathcal{P}(E)$, $\nu^\prime \ll \nu$ means that $\nu^\prime$ is absolutely continuous with respect to $\nu$, and $d \nu^\prime / d \nu$ is the Radon-Nikodym derivative of $\nu^\prime$ with respect to $\nu$. The KL divergence of $\nu^\prime$ with respect to $\nu$ is defined as
\begin{equation*} 
    D_{KL}(\nu^\prime \| \nu) = \begin{cases} 
\int_E \ln(d\nu^\prime/d\nu) d\nu^\prime & \text{ if } \nu^\prime \ll \nu \\
\infty &\text{ otherwise. }
\end{cases}
\end{equation*}

\subsection{Problem statement}
Let $(\Omega, \mathcal{F}, \{\mathcal{F}_t\}_{t=0}^T,  \mathbb{P})$ be a filtered probability space satisfying the usual conditions, and let $W = (W_t)_{t=0}^T$ be a $d$-dimensional standard Brownian motion adapted to $\{\mathcal{F}_t\}_{t=0}^T$. The action space $(\mathcal{A}, d_\mathcal{A})$ and the reference measure $\mu$ satisfy Assumption \ref{assumption:action_space_ref_measure}. Let $T > 0$ be a time horizon, $\beta \geq 0$ be a discount factor, and $\tau > 0$ be a temperature parameter. In the case of $T = \infty$, $\beta$ must be positive, and $g$ (and every term involving it) is omitted. Let
\begin{equation*}
\begin{split}
    & b: Q \times \mathcal{A} \mapsto \mathbb{R}^d \text{, } \sigma: Q \times \mathcal{A} \mapsto \mathbb{R}^{d \times d}\text{, } \Sigma = \sigma \sigma ^T \text{, }\\
    &r: Q \times \mathcal{A} \mapsto \mathbb{R} \text{, and } g: \mathbb{R}^d \mapsto \mathbb{R}.
\end{split}
\end{equation*}
When $T$ is finite, we may write $t$ as a subscript, e.g. $r(t, x, a)$ as $r_t(x, a)$. In the infinite-horizon case, this is superfluous, as $b$, $\sigma$, and $r$ are assumed to be time-independent.

We consider only measure-valued feedback controls $\pi: Q \mapsto \mathcal{P}(\mathcal{A})$ that belong to a class of admissible policies $\Pi$, defined as
\begin{equation*}
    \Pi = \big\{\pi: Q \mapsto \mathcal{P}(\mathcal{A}) \text{ is measurable }\colon \pi(\cdot | t, x) \ll \mu \text{ for all } (t, x) \in Q\big\}.
\end{equation*}
For $\nu \in \mathcal{P}(\mathcal{A})$, its entropy regularizer is $\mathcal{H}(\nu) = D_{KL}(\nu \| \mu)$. If $\pi, \pi^\prime \in \Pi$, then we may write $D_{KL}(\pi \| \pi^\prime)(t, x)$ instead of $D_{KL}(\pi_t(x) \| \pi^\prime_t(x))$. We might also write $\pi(\cdot | t, x)$ as $\pi_t(x)$. The functions $\tilde{r}^\pi$, $\tilde{b}^\pi$, $\tilde{\sigma}^\pi$, and $\tilde{\Sigma}^\pi$ are defined on $Q$ as:
\begin{equation*}
\begin{split}
    &\tilde{b}^\pi_t(x) = \int_\mathcal{A} b_t(x, a) \pi(da | t, x), \quad \tilde{\sigma}^\pi_t(x) = \bigg\{ \int_\mathcal{A} \sigma_t(x, a) \sigma^T_t(x, a) \pi(da | t, x) \bigg\}^{\frac12}\hspace{-.1cm}, \\
    &\tilde{\Sigma}^\pi_t(x) = (\tilde{\sigma}^\pi_t(x))^2 \text{,\ and }\;\tilde{r}^\pi_t(x) = \int_\mathcal{A} r_t(x, a) \pi(da | t, x).
\end{split}
\end{equation*}
Let $\xi$ be the initial condition (Assumption \ref{assumption:initial_condition}). Heuristically, $\pi \in \Pi$ controls the SDE
\begin{equation}\label{eq:unaveraged_SDE}
\begin{cases}
    dX^\pi_t = b_t(X^\pi_t, a^\pi_t) dt + \sigma_t(X^\pi_t, a^\pi_t) dW_t \\
    X^\pi_0 = \xi,
\end{cases}
\end{equation}
by sampling an action $a^\pi_t$ from $\pi(\cdot | t, X^\pi_t)$ at every $t \in [0, T]$ -- in other words, Equation \ref{eq:unaveraged_SDE} is an SDE with random coefficients. While Equation \ref{eq:unaveraged_SDE} may or may not be well-posed due to the sampling of actions in $\sigma$, we can ``average out" the sampling as in \cite[Section 2.1]{WZZ20} by defining the process $\tilde{X}^\pi$ solving the following SDE:
\begin{equation}\label{eq:averaged_SDE}
\begin{cases}
    d\tilde{X}^\pi_t = \tilde{b}^\pi_t(\tilde{X}^\pi_t) dt + \tilde{\sigma}_t^\pi(\tilde{X}^\pi_t) dW_t \\  
    \tilde{X}^\pi_0 = \xi,
\end{cases}
\end{equation}
which is shown to be well-posed in the weak sense in the proof of Theorem \ref{theorem:uniform_L1_entropy_bounds}. When taking expectations of functionals of $\tilde{X}^\pi$ conditional on $\tilde{X}^\pi_t = x$, we write $\mathbb{E}_x[\cdot]$ or $\mathbb{E}[\cdot | \tilde{X}^\pi_t = x]$ or $\mathbb{E}_{\tilde{X}^\pi_t = x}[\cdot]$, with $t$ being omitted due to it always being clear from context. For $(t, x, a) \in Q \times \mathcal{A}$ and $\phi \in C^2(\mathbb{R}^d)$, we define the operators
\begin{equation}\label{eq:generator_def}
\begin{split}
    &\mathcal{L}^a_t \phi(x) = \langle b_t(x, a), \nabla \phi(x) \rangle + \frac{1}{2}\operatorname{tr} \big( \Sigma_t(x, a) \nabla^2 \phi(x) \big)\text{ and} \\
    &\tilde{\mathcal{L}}^\pi_t \phi(x) = \langle \tilde{b}^\pi_t(x), \nabla \phi(x) \rangle + \frac{1}{2}\operatorname{tr} \big( \tilde{\Sigma}^\pi_t(x) \nabla^2 \phi(x) \big).
\end{split}
\end{equation}
For $\pi \in \Pi$, we define the value function of $\pi$ at $(t, x) \in Q$ as:
\begin{equation}\label{eq:feynman_kac_target}
\begin{split}
    &v^\pi(t, x) = \mathbb{E}_{\tilde{X}^\pi_t = x} \bigg[e^{-\beta (T-t)} g(\tilde{X}^\pi_T) + \int_t^T e^{-\beta (s - t)} \big( \tilde{r}^\pi_s(\tilde{X}^\pi_s) - \tau \mathcal{H}(\pi_s(\tilde{X}^\pi_s)) \big) ds \bigg] \\
    & \qquad = \mathbb{E} \bigg[  e^{-\beta (T-t)} g(X^\pi_T) + \int_t^T e^{-\beta (s - t)} \bigg\{ \int_{\mathcal{A}} r_s(X^\pi_s, a_s) \frac{d\pi}{d\mu}(a_s | s, X^\pi_s) \mu(da_s) \\
    & \qquad \qquad - \tau \int_\mathcal{A} \frac{d\pi}{d\mu}(a_s | s, X^\pi_s)\ln \frac{d\pi}{d\mu}(a_s | s, X^\pi_s) \mu(da_s) \bigg\} ds \bigg| X^\pi_t = x \bigg],
\end{split}
\end{equation}
with the second equality coming from Markovian projection (see \cite[Theorem 3.6]{BS13} or \cite[Equation 9]{JZ23}), provided that $X^\pi$ is well-posed in the weak sense. Under suitable regularity assumptions, $v^\pi$ satisfies the following PDE in the classical sense (see Lemma \ref{lemma:holder_estimates_value_scale_discount}):
\begin{equation}\label{eq:lin_pde_policy}
\begin{cases}
    -\partial_t v^\pi = \tilde{r}^\pi - \tau \mathcal{H}(\pi) + \tilde{\mathcal{L}}^{\pi}_t v^\pi - \beta v^\pi& (t, x) \in [0, T) \times \mathbb{R}^d \\
    v^\pi(T, \cdot) = g & x \in \mathbb{R}^d.
\end{cases}
\end{equation}
$H^\pi: Q \times \mathcal{A} \mapsto \mathbb{R}$ is defined as the Hamiltonian of $\pi$:
\begin{equation*}
    H^\pi(t, x, a) = r_t(x, a) + \langle b_t(x, a), \nabla v^\pi(t, x) \rangle + \tfrac{1}{2}\operatorname{tr}\big(\Sigma_t(x, a) \nabla^2 v^\pi(t, x)\big).
\end{equation*}
This is the usual Hamiltonian with its last two arguments fixed to be $\nabla v^\pi(t, x)$ and $\nabla^2 v^\pi(t, x)$, which are the only arguments we use.

We want to solve the optimization problem
\begin{equation*}
    v^\ast(t, x) \overset{\text{def}}{=} \sup_{\pi \in \Pi} v^\pi(t, x), \text{ for } (t, x) \in Q,
\end{equation*}
and a policy $\pi \in \Pi$ is optimal if $v^{\pi} = v^\ast$ on $Q$. The goal of this paper is to construct iterates $\{\pi^n\}$ that converge to the optimal policy $\pi^\ast$ in an appropriate sense, and to quantify the rate of convergence.

Under suitable regularity assumptions, when $T < \infty$, $v^\ast$ is the unique classical solution to the fully nonlinear HJB equation:
\begin{equation}\label{eq:exp_HJB_pde}
\begin{cases}
    -\partial_t v^\ast = \tau \ln \big( \int_\mathcal{A} \exp(\tau^{-1}[r + \mathcal{L} v^\ast]) \ d\mu \big) -\beta v^\ast & (t, x) \in [0, T) \times \mathbb{R}^d \\
    v^\ast(T, x) = g(x) &  x \in \mathbb{R}^d,
\end{cases}
\end{equation}
and $v^\pi = v^\ast$. If $T = \infty$, Equation \ref{eq:exp_HJB_pde} reads as $\sup_{m \in \mathcal{P}(\mathcal{A})} \int_\mathcal{A} r + \mathcal{L}^a v^\ast dm - \tau \mathcal{H}(m) = \beta v^\ast$. Setting $H^{\pi^\ast} = H^\ast$, \cite[Equation 1.8]{TWZ25} shows that $\pi^\ast$ has the closed form
\begin{equation}\label{eq:optimal_policy_form}
    \frac{d\pi^\ast}{d\mu}(a | t, x) = \frac{\exp(\frac{1}{\tau}H^{\ast}(t, x, a))}{Z_{\ast}(t, x)}, \quad Z_{\ast}(t, x) = \int_\mathcal{A} \exp \bigg( \frac{1}{\tau} H^{\ast}(t, x, a^\prime) \bigg) \mu(da^\prime).
\end{equation}

\subsection{Assumptions}

Assumptions \ref{assumption:holder_coefficients}, \ref{assumption:initial_condition}, and \ref{assumption:action_space_ref_measure}, are standard -- see, for instance, \cite{HWZ24, MWZ26, TWZ25}. Assumption \ref{assumption:divergent_step_sizes} has no analogue in \cite{HWZ24, MWZ26, TWZ25}, but it is standard in the optimization literature \cite{RM1951}. Assumption \ref{assumption:quantify_vol_controllability} is the smallness assumption on the effect of the control on $\sigma$ and on $g$. Assumptions \ref{assumption:square_summable_step_sizes} and \ref{assumption:finite_modulus_of_score} concern $\{\lambda_n\}_{n=0}^\infty$ and $\xi$, and they are used only in Section \ref{sec:rates_of_convergence}.

\begin{assumption}\label{assumption:divergent_step_sizes}
Let the sequence of step sizes $\{\lambda_n\}_{n=0}^\infty \subseteq (0, \infty)$ be bounded above and satisfy $\sum_{n=0}^\infty \lambda_n (1+\lambda_n \tau)^{-1} = \infty$. This implies that $\sum_n \lambda_n = \infty$.
\end{assumption}

\begin{assumption}\label{assumption:holder_coefficients}
Let $\alpha \in (0, 1)$. For all $a \in \mathcal{A}$, $r(\cdot, a) \in C^{\alpha/2, \alpha}(Q; \mathbb{R})$, $b(\cdot, a) \in C^{\alpha/2, \alpha}(Q; \mathbb{R}^d)$, and $\sigma(\cdot, a), \Sigma(\cdot, a) \in C^{\alpha/2, \alpha}(Q; \mathbb{R}^{d \times d})$, and that $g \in C^{2+\alpha}(\mathbb{R}^d; \mathbb{R})$. $C_0 > 0$ is a constant such that $\Sigma \succeq C_0^{-1} I_d$ and
\begin{equation*}
    \sup_{a \in \mathcal{A}} \bigg\{ \|r(\cdot, a)\|_{\alpha/2, \alpha}, \|b(\cdot, a)\|_{\alpha/2, \alpha}, \|\Sigma(\cdot, a)\|_{\alpha/2, \alpha}\bigg\}, \|g\|_{2 + \alpha} \leq C_0.
\end{equation*}
For every compact subset  $\mathcal{K} \subseteq Q$, there exists a modulus of continuity $\omega_\mathcal{K}: [0, \infty) \mapsto [0, \infty)$ such that $\omega_\mathcal{K}(0+) = 0$ and such that for all $(t, x) \in \mathcal{K}$ and all $a, a^\prime \in \mathcal{A}$,
\begin{equation*}
    |b_t(x, a) - b_t(x, a^\prime)| + |\sigma_t(x, a) - \sigma_t(x, a^\prime)| + |r_t(x, a) - r_t(x, a^\prime)| \leq \omega_\mathcal{K}(d_\mathcal{A}(a, a^\prime)).
\end{equation*}
Finally, let $\Phi^0$ denote the potential of the initial policy (see Section \ref{sec:prox_method} for the precise definition of a potential); we assume that $\sup_{a \in \mathcal{A}} \|\Phi^0(a | \cdot)\|_{\alpha/2, \alpha} < \infty$.
\end{assumption}

\begin{assumption}\label{assumption:quantify_vol_controllability}
As in \cite{TWZ25}, there exists a function $\Sigma_0: Q \mapsto \mathbb{R}^{d \times d}$ belonging to $C^{\alpha/2, \alpha}(Q; \mathbb{R}^{d \times d})$ and constants $\varepsilon_0, \varepsilon_1 \in [0, 1]$, such that
\begin{equation*}
    \sup_{a \in \mathcal{A}} \big\| \Sigma(\cdot, a) - \Sigma_0 \big\|_\infty \leq \varepsilon_0, \ \sup_{a \in \mathcal{A}} \big[ \Sigma(\cdot, a) - \Sigma_0 \big]_{\alpha/2, \alpha} \leq \varepsilon_1.
\end{equation*}
$\varepsilon_0$ and $\varepsilon_1$ quantify how much the controlled diffusion coefficient $\Sigma$ differs from an uncontrolled one $\Sigma_0$. Assume that there exists some $\eta_1$ depending only on $C_0$, $\tau$, $d$, $\alpha$, and the initial policy such that $\varepsilon_1 \leq \eta_1$ and $\beta \geq \eta_1^{-1}$, and assume that $\varepsilon_0 \leq \eta_1 \beta^{-\alpha/2}$. Assume that the $C^{2 + \alpha}(Q)$ norm of $g$ is at most $\eta_g$, where $\eta_g$ only depends on $\eta_1$ and $\varepsilon_1$. For the precise statement, see Equation \ref{eq:smallness}. 
\end{assumption}

\begin{assumption}\label{assumption:initial_condition}
$\xi \in L^2(\Omega, \mathcal{F}_0, \mathbb{P}; \mathbb{R}^d)$ and has a continuous probability density $p_\xi$ with respect to Lebesgue measure such that $p_\xi > 0$ Lebesgue-a.e.
\end{assumption}

\begin{assumption}\label{assumption:action_space_ref_measure}
$(\mathcal{A}, d_\mathcal{A})$ is a compact metric space. $\mu \in \mathcal{P}(\mathcal{A})$ is a reference measure such that $\operatorname{supp}(\mu) = \mathcal{A}$.
\end{assumption}

The next two assumptions are used only in the proof of the convergence rate (Section \ref{sec:rates_of_convergence}). Under Assumption \ref{assumption:square_summable_step_sizes}, we prove that the rate of convergence of the proximal method is at least superpolynomial (Theorem \ref{theorem:rates_of_convergence}(1)). Under Assumption \ref{assumption:finite_modulus_of_score}, we prove that the rate of convergence is at least exponential (Theorem \ref{theorem:rates_of_convergence}(2)).

\begin{assumption}\label{assumption:square_summable_step_sizes}
$\{\lambda_n\}_{n=0}^\infty$ satisfies $\sum_n \lambda_n^2 (1+\lambda_n \tau)^{-2} < \infty$. If $\{\lambda_n\}_{n=0}^\infty$ is bounded, then this implies that $\{\lambda_n\}_{n=0}^\infty$ is square-summable.
\end{assumption}

\begin{assumption}\label{assumption:finite_modulus_of_score}
Let the oscillation of the logarithm of $f: \mathbb{R}^d \mapsto (0, \infty)$ be:
\begin{equation*}
    \operatorname{osc}_f(s) = \sup \big\{ \big| \ln f(x) - \ln f(y) \big| \colon |x - y| \leq s \big\}.
\end{equation*}
Assume that there exists some $s_0 > 0$ such that $\operatorname{osc}_{p_\xi}(s_0)$ is finite. For example, densities $p_\xi$ such that $\ln p_\xi$ is $\gamma$-H\"{o}lder continuous for some $\gamma \in (0, 1]$ satisfy this assumption; on the other hand, Gaussian initial laws do not.
\end{assumption}


An example of a choice of step size that satisfies Assumptions \ref{assumption:divergent_step_sizes} and \ref{assumption:square_summable_step_sizes} is
\begin{equation}\label{eq:experiment_step_size}
    \lambda_n^{(k)} = \frac{\sqrt{n + 1} - \sqrt{n}}{1 + k^{-1}\ln (n + 1)},
\end{equation}
for $k \in \mathbb{Z}^+$ and $n \in \mathbb{N}$. It can be checked that by the integral test, $\{\lambda_n^{(k)}\}_{n \in \mathbb{N}}$ is square-summable but divergent. In connection to Theorem \ref{theorem:rates_of_convergence}, it is useful to note that the partial sums $S^{(k)}_N = \sum_{n=0}^N \lambda_n^{(k)}$ satisfy
\begin{equation*}
    \frac{\sqrt{N + 1}}{1 + k^{-1} \ln (N + 1)} \leq S^{(k)}_N \leq \sqrt{N + 1}.
\end{equation*}

\subsection{Outline}
Section \ref{sec:prox_method} introduces the proximal method, Section \ref{sec:qualitative_convergence} shows that its iterates $\pi^n$ and their value functions $v^n$ converge in an appropriate sense to $\pi^\ast$ and $v^\ast$, Section \ref{sec:rates_of_convergence} proves the convergence rates, and Section \ref{sec:experiments} contains an experiment on options pricing under uncertain volatility. The proof strategy is summarized below.
\begin{enumerate}
    \item Using conditions similar to those of \cite{TWZ25}, we prove uniform $C^{1+\alpha/2,2+\alpha}$ estimates on the value functions $v^n$ (Theorem \ref{theorem:uniform_bounds_value_fctn_entropy}). Corollary \ref{corollary:uniqueness_of_holder_limit} and an ascent lemma (Lemma \ref{lemma:ascent_lemma}) show that $\{v^n\}$ converges to a unique limit $v$.
    \item In Theorem \ref{theorem:uniform_L1_entropy_bounds}, we construct an appropriate measure $\varphi_T$ on $Q$ such that a subsequence $\{\pi^{n_k}\}$ converges in weak $L^1(\varphi_T \otimes \mu)$ to some policy $\pi$.
    \item In Lemma \ref{lemma:convergence_in_dKL_dTV} and Corollary \ref{corollary:convergence_in_dKL_dTV_for_prox_iterates}, we prove that $\{\pi^{n_k}\}$ converges to $\pi$ in strong $L^1(\varphi_T \otimes \mu)$ (i.e., in total variation, in the sense that $\int_Q d_{TV}(\pi^{n_k}, \pi) d\varphi_T$ converges to $0$), as well as in $D_{KL}$.
    \item Next, we prove that the value function of $\pi$ is $v$ (Lemma \ref{lemma:vals_of_holder_limit_satisfies_correct_PDE}). Moreover, $\{\pi^n\}$, not just a subsequence, converges to the same limit, and the limit is the global optimizer $\pi^\ast$ (Theorem \ref{theorem:full_sequence_convergence_to_optimizer}).
    \item Finally, we prove a recurrence relation for $D_{KL}(\pi^\ast \| \pi^n)$, and use a discrete Gr\"onwall inequality to prove rates of convergence (Theorem \ref{theorem:rates_of_convergence}).
\end{enumerate}

\section{A proximal gradient method for policies}\label{sec:prox_method}

At the $n$-th iteration, denote the $n$-th iterate to be $\pi^n$, whose potential is $\Phi^n$, in the sense that
\begin{equation*}
    \frac{d\pi^n}{d\mu}(a|t, x) = \frac{\exp(\Phi^n(t, x, a))}{Z_n(t, x)}, \text{ where } Z_n(t, x) = \int_\mathcal{A} \exp(\Phi^n(t, x, a^\prime)) \mu(da^\prime).
\end{equation*}
The intuition behind the proximal method is as follows: the Hamiltonian $H^n$ of the policy $\pi^n$ is interpreted as a gradient of $v^n$ with respect to the policy (see Lemma \ref{supplementary_lemma:performance_difference_lemma}), so we define $\Phi^{n+\frac{1}{2}}$ to be $\Phi^n + \lambda_n H^n$, where $\Phi^{n+\frac{1}{2}}$ is the potential of an intermediate policy $\pi^{n+\frac{1}{2}}$, in a procedure reminiscent of mirror ascent. To account for the entropy regularization, we update from $\pi^{n+\frac{1}{2}}$ to $\pi^{n+1}$ via solving a maximization problem. That maximization problem is inspired by the Moreau envelope, which is central to the proximal gradient descent algorithm in the classical finite-dimensional Euclidean setting and is defined as an infimal convolution of the objective function with a quadratic penalty. However, when optimizing Gibbs measures, replacing the quadratic penalty with the KL divergence ensures that the maximization problem has a simple and explicit solution, which we define as $\pi^{n+1}$. 

\begin{algorithm}[htbp]
\caption{Proximal gradient method}\label{alg:prox}
\begin{algorithmic}[1]
\Require{Initial policy $\pi^0$, step sizes $\{\lambda_n\}_{n=0}^\infty$}
\For{$n = 0, 1, \ldots$}

\State Update from $\pi^n$ to $\pi^{n+\frac{1}{2}}$ via a mirror ascent step:
\begin{equation*}
\begin{split}
    &\pi^{n+\frac{1}{2}}(\cdot | t, x) = \underset{m \in \mathcal{P}(\mathcal{A})}{\operatorname{argmax}} \bigg\{ \int_\mathcal{A} H^n(t, x, a) m(da) - \frac{1}{\lambda_n}D_{KL}\big(m \| \pi^n(\cdot | t, x) \big) \bigg\} \\
\end{split}
\end{equation*}

\State Update from $\pi^{n+\frac{1}{2}}$ to $\pi^{n+1}$ via a proximal step:
\begin{equation*}
\begin{split}
    &\pi^{n+1}(\cdot | t, x) = \underset{m \in \mathcal{P}(\mathcal{A})}{\operatorname{argmin}} \bigg\{ \mathcal{H}(m) + \frac{1}{\lambda_n \tau}D_{KL} \big(m \| \pi^{n+\frac{1}{2}}(\cdot | t, x) \big)\bigg\}
\end{split}
\end{equation*}

\EndFor
\end{algorithmic}
\end{algorithm}

The optimality conditions associated with both optimization problems in Algorithm \ref{alg:prox} yield, for every $(t, x) \in Q$ and every $a \in \mathcal{A}$:
\begin{equation*}
    \ln\bigg( \frac{d\pi^{n+1}}{d\mu}(a | t, x) \bigg) = \frac{1}{1 + \lambda_n \tau}\bigg( \lambda_n H^n(t, x, a) + \ln\bigg( \frac{d\pi^n}{d\mu}(a | t, x) \bigg)\bigg).
\end{equation*}
Note that $\ln \tfrac{d\pi^n}{d\mu} = \Phi^n - \ln Z_n$ for every $n$; because $Z_n$ is only a function of $(t, x)$, we can instead write the update purely in terms of the potentials $\Phi^n$ as
\begin{equation}\label{eq:prox_method}
    \Phi^{n+1}(t, x, a) = \frac{1}{1 + \lambda_n \tau} \bigg( \lambda_n H^n(t, x, a) + \Phi^n(t, x, a) \bigg).
\end{equation}
As the update above is much simpler than Algorithm \ref{alg:prox}, we will often use it in place of Algorithm \ref{alg:prox} from now on. An advantage of Equation \ref{eq:prox_method} is the damping factor of $(1 + \lambda_n \tau)^{-1}$, because it causes Equation \ref{eq:prox_method} to be a convex combination of $\tau^{-1}H^n$ and $\Phi^n$ with weights $\lambda_n\tau(1 + \lambda_n \tau)^{-1}$ and $(1 + \lambda_n \tau)^{-1}$. So, if $H^n$ is bounded, uniformly in $n$, then $\Phi^n$ can also be proven to be uniformly bounded (Theorem \ref{theorem:uniform_bounds_value_fctn_entropy}). Moreover, the contribution of $\Phi^k$ to $\Phi^{n+1}$ is damped by $\prod_{j=k}^n(1 + \lambda_j \tau)^{-1}$, which vanishes for every fixed $k$ and as $n \rightarrow \infty$ (Corollary \ref{corollary:convergence_in_dKL_dTV_for_prox_iterates}). This is a crucial ingredient in the proof that $\Phi^n \rightarrow \Phi^\ast$, the potential of $\pi^\ast$, in some topology. Now, denote
\begin{equation}\label{eq:prox_method_reduced}
\begin{split}
    &H^n_0(t, x, a) = r_t(x, a) + \langle b_t(x, a), \nabla v^n \rangle + \frac{1}{2}\operatorname{tr}\big((\Sigma - \Sigma_0)(t, x, a) \nabla^2 v^n(t, x)\big).
\end{split}\end{equation}
Because $H^n$ and $H^n_0$ only differ by the $a$-independent term $\operatorname{tr}(\Sigma_0 \nabla^2 v^n)$, we can unroll the recursion and equivalently re-write the update for the proximal method as:
\begin{equation*}
    \psi^{n+1}(t, x, a) = \frac{1}{1 + \lambda_n \tau} \bigg( \lambda_n H^n_0(t, x, a) + \psi^n(t, x, a) \bigg),
\end{equation*}
with $\psi^0 = \Phi^0$. $\pi^{n+1}(\cdot | t, x)$ does not change if we use the new update and use $\psi^n$ as the potential of $\pi^n$ instead of $\Phi^n$. Since the formulation with $\psi^n$ and the formulation with $\Phi^n$ yield the same measures, we can switch between them freely, though we only use $\psi^n$ when proving the uniform $C^{1+\alpha/2, 2+\alpha}$ bounds on $v^n$.
    
\section{Convergence of policies and value functions}\label{sec:qualitative_convergence}

In Subsection \ref{subsec:value_fctn_holder_bounds}, we prove the uniform $C^{1+\alpha/2, 2+\alpha}$ bounds on $v^n$. In Subsection \ref{subsec:existence_of_convergent_subsequences}, we show that there exist subsequences of $\pi^n$ that are convergent in a suitable weak $L^1$ sense to some $\pi \in \Pi$ and that weak convergence can be upgraded to strong $L^1$ convergence. In Subsection \ref{subsec:convergence_of_entire_seq}, we show that the entire sequence of $\pi^n$ converges strongly to $\pi$, that $v^n$ converges to $v^\pi$, and that $\pi = \pi^\ast$.

\subsection{Uniform H\"{o}lder bounds on the value functions}\label{subsec:value_fctn_holder_bounds}

Firstly, we prove an ascent lemma (Lemma \ref{lemma:ascent_lemma}). Then, we verify that the PDEs for $v^n$ are well-posed in a classical sense (Lemmas \ref{lemma:holder_regularity_of_policy_b_sigma_r_entropy} and \ref{lemma:holder_estimates_value_scale_discount}), and that if $\pi^n$ is updated according to the proximal method and if $\varepsilon_0$, $\varepsilon_1$, $\beta$, and $\|g\|_{2+\alpha}$ are small enough, then $v^n$ is bounded uniformly in $C^{1+\alpha/2, 2+\alpha}(Q)$ (Theorem \ref{theorem:uniform_bounds_value_fctn_entropy}). Finally, we show that the entire sequence $v^n$ converges locally uniformly to some $v$ in $C^{1+\alpha/2, 2+\alpha}(Q)$.

\begin{lemma}\label{lemma:ascent_lemma}
Assume that Assumptions \ref{assumption:holder_coefficients} and \ref{assumption:action_space_ref_measure} hold. Let $\{\pi^n\}_{n=0}^\infty$ be the iterates of the proximal method. Then, for all $n \in \mathbb{N}$ and for all $(t, x) \in Q$,
\begin{equation*}
\begin{split}
    &(v^{n+1} - v^n)(t, x) = \mathbb{E}_x\bigg[ \int_t^T e^{-\beta(s-t)} \bigg\{\bigg( \tau + \frac{1}{\lambda_n}\bigg)D_{KL}(\pi^n\| \pi^{n+1})(s, \tilde{X}^{n+1}_s) \\
    & \qquad \qquad \qquad \qquad \qquad \qquad + \frac{1}{\lambda_n}D_{KL}(\pi^{n+1}\| \pi^n)(s, \tilde{X}^{n+1}_s) \bigg\}ds \bigg] \geq 0.
\end{split}
\end{equation*}
\end{lemma}
\begin{proof}
For simplicity, we only prove the result in the case of $\beta = 0$ and $T < \infty$. For any $\nu, \hat{\nu} \in \mathcal{P}(\mathcal{A})$ such that $\nu, \nu^\prime \ll \mu$, we can write
\begin{equation}\label{eq:difference_of_entropies}
    \mathcal{H}(\nu) - \mathcal{H}(\hat{\nu}) = \int_\mathcal{A} \bigg( \frac{d\nu}{d\mu} - \frac{d\hat{\nu}}{d\mu} \bigg) \ln \bigg( \frac{d\hat{\nu}}{d\mu} \bigg) \ d\mu - D_{KL}(\hat{\nu} \| \nu).
\end{equation}
Substituting into the performance-difference lemma (Lemma \ref{supplementary_lemma:performance_difference_lemma}), we obtain that for any $\pi, \hat{\pi} \in \Pi$ and $(t, x) \in Q$,
\begin{equation}\label{eq:pd_lemma_on_pi_n_pi_nplus1}
\begin{split}
    &(v^n - v^{{n+1}})(t, x) = \mathbb{E}_x \bigg[ \int_t^T H^n(s, \tilde{X}^{{n+1}}_s, a_s)(\pi^n - \pi^{n+1})(da_s | s, \tilde{X}^{{n+1}}_s) \\
    & \qquad - \tau D_{KL}(\pi^n \| \pi^{n+1})(s, \tilde{X}^{{n+1}}_s) \ ds\bigg] \\
    & \qquad - \tau \mathbb{E}_x \bigg[ \int_t^T \int_\mathcal{A} \ln\bigg( \frac{d\pi^{n+1}}{d\mu}(a_s | s, \tilde{X}^{{n+1}}_s) \bigg) (\pi^n - \pi^{n+1})(da_s | s, \tilde{X}^{{n+1}}_s) \ ds \bigg].
\end{split}
\end{equation}
Recall that the optimality of the proximal step implies that for all $(s, x, a) \in Q \times \mathcal{A}$,
\begin{equation*}
    \ln \frac{d\pi^{n+1}}{d\mu}  = \frac{1}{\lambda_n \tau} \bigg( \ln  \frac{d\pi^n}{d\mu} - \ln \frac{d\pi^{n+1}}{d\mu} \bigg) + \frac{1}{\tau} H^n.
\end{equation*}
Using the previous equation and the algebraic identity of
\begin{equation*}
    \bigg( \ln \frac{d\pi^n}{d\mu} - \ln \frac{d\pi^{n+1}}{d\mu} \bigg) \bigg( \frac{d\pi^n}{d\mu} - \frac{d\pi^{n+1}}{d\mu} \bigg) = \frac{d\pi^n}{d\mu} \ln \frac{d\pi^n}{d\pi^{n+1}} + \frac{d\pi^{n+1}}{d\mu} \ln  \frac{d\pi^{n+1}}{d\pi^n},
\end{equation*}
we can rewrite the third term in Equation \ref{eq:pd_lemma_on_pi_n_pi_nplus1} as:
\begin{equation*}
\begin{split}
    &\tau \mathbb{E}_x \bigg[ \int_t^T \int_\mathcal{A} \ln \bigg( \frac{d\pi^{n+1}}{d\mu}(a_s | s, \tilde{X}^{n+1}_s) \bigg) \big( \pi^n - \pi^{n+1} \big)(da_s | s, \tilde{X}^{n+1}_s) \ ds \bigg] \\
    & \qquad = \mathbb{E}_x \bigg[ \int_t^T \lambda_n^{-1} D_{KL}(\pi^n \| \pi^{n+1})(s, \tilde{X}^{n+1}_s) + \lambda_n^{-1} D_{KL}(\pi^{n+1} \| \pi^n)(s, \tilde{X}^{n+1}_s) \\
    & \qquad \qquad + \int_\mathcal{A} H^n(s, \tilde{X}^{n+1}_s, a_s) (\pi^n - \pi^{n+1})(da_s | s, \tilde{X}^{n+1}_s) \ ds\bigg].
\end{split}
\end{equation*}
Substituting the equation above into Equation \ref{eq:pd_lemma_on_pi_n_pi_nplus1} yields the conclusion.
\end{proof}
\begin{corollary}\label{corollary:needed_for_applying_finite_modulus_score}
    We can bound $(v^\ast - v^0)(t, x)$ for any $(t, x) \in Q$ by summing $(v^{n+1} - v^n)(t, x)$ and then using the property of $v^\ast$ that for every $\pi \in \Pi$ and $(t, x) \in Q$, $v^\ast(t, x)$ bounds $v^\pi(t, x)$ from above.
\end{corollary}

The proof of the following lemma follows \cite[Lemma 2.2]{TWZ25}, so it is in Appendix (Section \ref{supplementary_proof:lemma_holder_regularity_of_policy_b_sigma_r_entropy}).

\begin{lemma}\label{lemma:holder_regularity_of_policy_b_sigma_r_entropy}
Suppose that Assumptions \ref{assumption:holder_coefficients} and \ref{assumption:action_space_ref_measure} hold. Suppose $\psi: Q \times \mathcal{A} \mapsto \mathbb{R}$ belongs to $C^{\alpha / 2, \alpha}(Q)$, uniformly in $a$: $\sup_a \|\psi(\cdot, a)\|_{\alpha/2, \alpha} < \infty$. Define
\begin{equation*}
    \frac{d\pi}{d\mu}(a | t, x) = \frac{\exp(\psi(t, x, a))}{Z(t, x)} \text{, where } Z(t, x) = \int_\mathcal{A} \exp(\psi(t, x, a^\prime))\mu(da^\prime),
\end{equation*}
for every $(t, x) \in Q$. Then, there exists some $c \geq 1$ independent of $\psi$ such that:
\begin{enumerate}

\item $\pi$ belongs to $C^{\alpha / 2, \alpha}(Q)$, uniformly in $a$, and
\begin{equation*}
    \sup_{a \in \mathcal{A}} \|\pi(a | \cdot)\|_{\alpha/2, \alpha} \leq c \exp \bigg(c \sup_{a \in \mathcal{A}} \|\psi(\cdot, a)\|_{\alpha/2, \alpha} \bigg).
\end{equation*}

\item $(t, x) \mapsto \mathcal{H}(\pi_t(x))$ belongs to $C^{\alpha / 2, \alpha}(Q)$, and
\begin{equation*}
    \|\mathcal{H}(\pi)\|_{\alpha/2, \alpha} \leq c \exp \bigg( c \sup_a \|\psi(\cdot, a)\|_{\alpha/2, \alpha} \bigg).
\end{equation*}

\item $\tilde{b}^\pi$, $\tilde{\Sigma}^\pi$, and $\tilde{r}^\pi$ belong to $C^{\alpha/2, \alpha}(Q)$, and
\begin{equation*}
     \|\tilde{r}^\pi\|_{\alpha/2, \alpha}, \|\tilde{b}^\pi\|_{\alpha/2, \alpha}, \|\tilde{\Sigma}^\pi\|_{\alpha/2, \alpha} \leq C_0 \bigg (1 +  \sup_a \|\pi(a | \cdot)\|_{\alpha/2, \alpha} \bigg).
\end{equation*}

\end{enumerate}
\end{lemma}

\begin{lemma}\label{lemma:holder_estimates_value_scale_discount}
Let $T \in [0, \infty)$ and $\beta > 0$. Suppose that $\tilde{r}: Q \mapsto \mathbb{R}$, $\tilde{b}: Q \mapsto \mathbb{R}^d$, and $\tilde{\Sigma}: Q \mapsto \mathbb{R}^{d \times d}$ belong to their respective $C^{\alpha/2, \alpha}(Q)$ spaces. Suppose that there exists $\kappa > 0$ such that $\tilde{\Sigma} \succeq \kappa I_d$. Consider the PDE
\begin{equation*}
\begin{cases}
    -\partial_t v = \tilde{r} + \langle \tilde{b}, \nabla v \rangle + \frac{1}{2}\operatorname{tr}(\tilde{\Sigma} \nabla^2 v) - \beta v & (t, x) \in [0, T) \times \mathbb{R}^d \\
    v(T, \cdot) = g & x \in \mathbb{R}^d.
\end{cases}
\end{equation*}
Then, the PDE is well-posed in the classical sense. Moreover, its solution $v$ belongs to $C^{1 + \alpha / 2, 2 + \alpha}(Q)$, and there exists some constant $C > 0$ depending on $\|\tilde{b}\|_{\alpha/2, \alpha}$, $\|\tilde{\Sigma}\|_{\alpha/2, \alpha}$, $\kappa$, $d$, and $\alpha$ such that 
\begin{equation}
\begin{split}
    &\|v\|_\infty + \beta^{-1} \|\partial_t v\|_\infty + \beta^{-1/2} \|\nabla v\|_\infty + \beta^{-1} \sum_{ij} \|\partial_{ij} v\|_\infty + \beta^{-1 - \frac{\alpha}{2}}[v]_{1+\alpha/2, 2+\alpha} \\ 
    & \qquad \leq C \bigg\{\beta^{-1} \|\tilde{r}\|_{\alpha/2, \alpha} + \|g\|_{2 + \alpha} \bigg\}.
\end{split}
\end{equation}
\end{lemma}
If $T = \infty$, then $\tilde{r}$, $\tilde{b}$, $\tilde{\Sigma}$ are assumed to be independent of $t$, there is no terminal condition $v(T, \cdot) = g$, and $v$ is independent of $t$ (see \cite[Lemma 2.1]{TWZ25}).

\begin{theorem}\label{theorem:uniform_bounds_value_fctn_entropy}
Assume that Assumptions \ref{assumption:holder_coefficients} and \ref{assumption:action_space_ref_measure} hold. For all $n$, denote $A_n = \sup_{a \in \mathcal{A}} \|\psi^n(\cdot, a)\|_{\alpha/2, \alpha}$. Assume that $A_0 < \infty$. Then, there exist $\varepsilon_1$ small enough and $\beta$ large enough, in a way depending only on $\tau$, $C_0$, $d$, $\alpha$, and $A_0$, and there there exists $\varepsilon_0$ depending only on $\tau$, $C_0$, $d$, $\alpha$, $A_0$, and $\beta$, such that if $\|g\|_{2+\alpha}$ is small enough in a way depending only on $\tau$, $C_0$, $d$, $\alpha$, $A_0$, $\beta$, $\varepsilon_0$, and $\varepsilon_1$, then
\begin{equation}
    \sup_n \bigg\{ \|v^n\|_{1+\alpha/2, 2+\alpha} + \|\mathcal{H}(\pi^n)\|_{\alpha/2, \alpha} + \sup_{a \in \mathcal{A}} \|\psi^n(\cdot, a)\|_{\alpha/2, \alpha} \bigg\} < \infty.
\end{equation}
\end{theorem}
\begin{proof}
Firstly, we only do the proof for the parabolic case where $T < \infty$ and where there is a terminal reward $g$. The proof for the elliptic case follows essentially the same argument.
Define the quantities $P$ and $R$, depending on $\rho$, $\varepsilon_0$, $\varepsilon_1$, and $\alpha$:
\begin{equation}
\begin{split}
    &P = \beta^{-\frac{1}{2}} + (1 + \varepsilon_0) \beta^{\frac{\alpha - 1}{2}} + \varepsilon_1 + \varepsilon_0 \beta^{\frac{\alpha}{2}} \\
    &R = \beta^{\frac{1}{2}} + (1 + \varepsilon_0) \beta^{\frac{1 + \alpha}{2}} + \varepsilon_1 + \varepsilon_0 \beta^{1 + \frac{\alpha}{2}}.
\end{split}
\end{equation}
\quad Let $\psi: Q \times \mathcal{A} \mapsto \mathbb{R}$ be as in Lemma \ref{lemma:holder_regularity_of_policy_b_sigma_r_entropy}, and let $A = \sup_a \|\psi(\cdot, a)\|_{\alpha/2, \alpha}$. If one were to apply Lemma \ref{lemma:holder_estimates_value_scale_discount} to estimate the $C^{1+\alpha/2, 2+\alpha}(Q)$ norm of the value function of the policy whose potential is $\psi$, then one would see that the constant $C$ from Lemma \ref{lemma:holder_estimates_value_scale_discount} is a non-decreasing function of $A$; consequently we denote it as $C(A)$. We apply Lemmas \ref{lemma:holder_regularity_of_policy_b_sigma_r_entropy} and \ref{lemma:holder_estimates_value_scale_discount} and Equation \ref{eq:prox_method_reduced} to estimate $\|H^n_0(\cdot, a) \|_{\alpha/2, \alpha}$ and $A_{n+1}$:
\begin{equation}\label{eq:recursion_An}
\begin{split}
    &\sup_{a \in \mathcal{A}} \big\|H^n_0(\cdot, a) \big\|_{\alpha/2, \alpha} \leq C_0 + C(A_n) \bigg\{ \|\tilde{r}^n - \tau \mathcal{H}(\pi^n)\|_{\alpha/2, \alpha} + \|g\|_{2+\alpha} \bigg\} \\
    &A_{n+1} \leq \frac{\lambda_n [C_0 + C(A_n) (2C_0 + \tau) e^{cM} P + C(A_n) \|g\|_{2+\alpha} R] + A_n}{1 + \lambda_n \tau}
\end{split}
\end{equation}
Define the quantities $M = \max\{A_0, 2C_0 \tau^{-1}, 1\}$, $\delta = \tau M - C_0$, and $K = C(M) (2 C_0 + \tau) c \exp(cM)$. We assume $\beta$, $\varepsilon_1$, $\varepsilon_0$, and $g$ satisfy the following bounds:
\begin{equation}\label{eq:smallness}
\begin{split}
    &\beta \geq \max\bigg\{ \bigg(\frac{8(K + 1)}{\delta}\bigg)^2, \bigg( \frac{16(K + 1)}{\delta} \bigg)^{\frac{2}{1-\alpha}}\bigg\}, \, \varepsilon_1 \leq \frac{\delta}{8(K + 1)}, \\
    &\varepsilon_0 \leq \frac{\delta}{8(K + 1) \beta^{\alpha/2}} \text{, and } \|g\|_{2+\alpha} \leq \frac{\delta}{2(C(M) + 1)R}.
\end{split}
\end{equation}
In Equation \ref{eq:smallness}, and in the context of Assumption \ref{assumption:quantify_vol_controllability}, $\eta_1$ is the minimum of the RHS of the top-left equation and the reciprocal of the RHS of the top-right equation. $\eta_g$ is the quantity on the RHS of the equation bounding $\|g\|_{2+\alpha}$. Using these bounds, we can show that $KP + C(M)\|g\|_{2+\alpha} R \leq \delta$. From the definition of $M$, $A_0$ is at most $M$. For the sake of induction, suppose that $A_1, A_2, \ldots, A_n$ are at most $M$. Continuing from Equation \ref{eq:recursion_An}, 
\begin{equation}
\begin{split}
    &A_{n+1} \leq \frac{\lambda_n(C_0 + KP + C(M)\|g\|_{2+\alpha}R) + A_n}{1 + \lambda_n \tau} \\
    &\qquad \leq \frac{\lambda_n(C_0 + \delta) + M}{1 + \lambda_n \tau} \leq \frac{\lambda_n \tau M + M}{1 + \lambda_n \tau} = M.
\end{split}
\end{equation}
From this, we conclude that $A_n$ is uniformly bounded in $n$. Therefore, by Lemmas \ref{lemma:holder_regularity_of_policy_b_sigma_r_entropy} and \ref{lemma:holder_estimates_value_scale_discount}, we can also conclude that $\mathcal{H}(\pi^n)$ and $v^n$ are uniformly bounded in $n$, in $C^{\alpha/2, \alpha}(Q)$ and $C^{1+\alpha/2, 2+\alpha}(Q)$ respectively.
\end{proof}

The values on $\varepsilon_0$, $\varepsilon_1$, $\beta$, and $\|g\|_{2+\alpha}$ are not used anywhere else in this paper except in Assumption \ref{assumption:quantify_vol_controllability}. This is in contrast to \cite[Theorem 3.2]{TWZ25}, where $\varepsilon_0$ is used in the proof of the rate of convergence of PIA. 

\begin{remark}
The proof of Theorem \ref{theorem:uniform_bounds_value_fctn_entropy} shows that in the case of $T < \infty$, even if $\varepsilon_0 = 0$, $\beta$ must still be assumed to be large enough, in contrast to the analyses of PIA in the infinite-horizon case in \cite{TWZ25} and the finite-horizon case in \cite{MWZ26}. One reason is that regardless of how large $\beta$ is, the $C^{2+\alpha}$ norm of $g(x\beta^{-1/2})$ is bounded from below by $\|g\|_\infty$, so at the $n$-th iteration, the bound on $A_{n+1}$ is increased by at least $\lambda_n(1+\lambda_n\tau)^{-1}\|g\|_\infty$. Thus, we must assume that $\|g\|_\infty$ is small enough \textit{a priori}, a factor that is not present in \cite{TWZ25}. Having said that, we suspect that the necessity of the smallness assumption on $g$ is an artifact of the proof technique, because \cite{MWZ26} requires no smallness condition on $g$ to prove that PIA converges at a superexponential rate in the finite-horizon setting.
\end{remark}

Corollary \ref{corollary:uniqueness_of_holder_limit} asserts that $v^n$ converges in $C^{1+\alpha/2, 2+\alpha}(Q)$, not just a subsequence. Its proof is in Appendix \ref{supplementary:proof_of_val_fctn_convergence}. However, we do not use this corollary until Lemma \ref{lemma:vals_of_holder_limit_satisfies_correct_PDE} because the results of Section \ref{subsec:existence_of_convergent_subsequences} hold in a subsequential, more general setting.

\begin{corollary}\label{corollary:uniqueness_of_holder_limit}
Under Assumptions \ref{assumption:holder_coefficients}--\ref{assumption:action_space_ref_measure}, there exists a unique function $v$ in $C^{1+\alpha/2, 2+\alpha}(Q)$ such that $v^n \rightarrow v$ in $C^{1+\alpha/2, 2+\alpha}(Q)$ uniformly on compact sets.
\end{corollary}

\subsection{Existence of convergent subsequences of policies and value functions} \label{subsec:existence_of_convergent_subsequences}

We show that $\{\pi^n\}$ is relatively compact in $\Pi$ with respect to some measure $\varphi_T$ (or $\varphi$ when $T = \infty$). Then, we extract a subsequence of $\pi^n$ that converges in a weak $L^1$ sense (Theorem \ref{theorem:uniform_L1_entropy_bounds}) and show that along a further subsequence, it converges in $d_{TV}$ (which is strong $L^1$ for probability densities) and in $D_{KL}$ (Lemma \ref{lemma:convergence_in_dKL_dTV}). These results hold in a stronger sense for the iterates of the proximal method (Corollaries \ref{corollary:convergence_in_dKL_dTV_for_prox_iterates} and \ref{corollary:lp_convergence_entropies} and Remark \ref{remark:limit_of_prox_iterates_is_holder}). In this section, $\varphi_T$ and $\varphi$ serve only to show $v^n \rightarrow v^\ast$ locally uniformly and to prove that $\Phi^n$ converges to $\Phi^\ast$ in some meaningful sense. Finally, Subsections \ref{subsec:existence_of_convergent_subsequences} and \ref{subsec:convergence_of_entire_seq} show that the proof of the convergence of Algorithm \ref{alg:prox} can be adapted to the case of an infinite time horizon, mainly in Lemma \ref{lemma:extension_to_infinite_horizon}.

\begin{theorem}\label{theorem:uniform_L1_entropy_bounds}
Suppose that Assumptions \ref{assumption:holder_coefficients}, \ref{assumption:initial_condition}, and \ref{assumption:action_space_ref_measure} hold. Suppose that $\{\pi^n\}_{n=0}^\infty$ is a sequence in $\Pi$ such that $v^0 \leq v^n$ pointwise for all $n$. Then there exists a density $\varphi_T$ on $Q$ depending on $\xi$ such that
\begin{equation*}
    \sup_{n \in \mathbb{N}} \int_{Q} \mathcal{H}(\pi^n_t(x)) \varphi_T(dx, dt)< \infty.
\end{equation*}
Moreover, there exists a subsequence $\{n_k\}$ and $\pi \in \Pi$ such that $\pi^{n_k} \rightharpoonup \pi$ in the weak $L^1$ topology $\sigma(L^1, L^\infty)$ on the measure space $(Q \times \mathcal{A}, \varphi_T \otimes \mu)$.
\end{theorem}
\begin{proof}

Let $\tilde{X}^n$ denote the solution to the exploratory SDE of $\pi^n$ (Equation \ref{eq:averaged_SDE}) with initial condition $\tilde{X}^n_0 = \xi$, whose probability density function $\rho^n = \rho^n_{\xi}$ solves the Fokker-Planck equation in the distributional sense:
\begin{equation}\label{eq:fokker_planck_Xn}
\begin{cases}
    \partial_t \rho^n = -\operatorname{div}_x\big\{\tilde{b}^n \rho^n \big\} + \frac{1}{2} \sum_{i, j=1}^d \partial_{x_i x_j}^2 \big\{ (\tilde{\Sigma}^n)_{ij} \rho^n \big\} & (t, x) \in (0, T] \times \mathbb{R}^d \\
    \rho^n(0, x) = p_\xi(x).
\end{cases}
\end{equation}
Due to Lemma \ref{lemma:holder_regularity_of_policy_b_sigma_r_entropy} and \cite[Theorem 7.2.1]{SV1969}, Equation \ref{eq:averaged_SDE} has a unique weak solution, so the PDE above is well-posed in the distributional sense. Let $\Gamma: Q^2 \mapsto \mathbb{R}$ be the fundamental solution of Equation \ref{eq:fokker_planck_Xn}. From \cite[Equation F.4]{Aro1968}, $\rho^n$ follows the representation formula $\rho^n(s, y) = \int_{\mathbb{R}^d} \Gamma(s, y; 0, x) p_\xi(x) dx$ in the classical sense on $(0, T] \times \mathbb{R}^d$. By \cite[Theorem 7]{Aro1968}, due to Assumption \ref{assumption:holder_coefficients}, there exist constants $C, \alpha_1, \alpha_2 > 0$ depending only on $C_0$ and $T$ such that
\begin{equation}\label{eq:aronson_double_sided_bound}
    C^{-1} G_{s/2\alpha_1}(y - x) \leq \Gamma(s, y; 0, x) \leq C G_{s/2\alpha_2}(y - x)
\end{equation}
for all $(s, y) \in (0, T] \times \mathbb{R}^d$, where $G_\alpha(z)$ is the heat kernel with variance $\alpha > 0$ (not to be confused with the H\"{o}lder exponent) and is the fundamental solution of the heat equation $\partial_t u = \alpha \Delta u$. Thus, for all $n$, $\rho^n$ is bounded below, by Chapman-Kolmogorov:
\begin{equation}\label{eq:lower_bound_on_rho}
    \rho^n(s, y) = \int_{\mathbb{R}^d} \Gamma(s, y; 0, x) p_\xi(x) dx \geq C^{-1} (G_{s/2\alpha_1} \ast p_\xi)(x).
\end{equation}
Denote $\varphi_T: Q \mapsto (0, \infty)$ to be $G_{t/2\alpha_1} \ast p_\xi(x)$; it can be shown that for any compact set $\mathcal{K} \subseteq Q$, $\varphi_T$ can be shown to be bounded from below on $\mathcal{K}$, since $G$ is bounded from below on $\mathcal{K}$ and $p_\xi > 0$. Suppose for the sake of contradiction that along some subsequence $\{n_k\}$, $\|\mathcal{H}(\pi^{n_k})\|_{L^1(\varphi_T)}$ diverges to $\infty$ as $k \rightarrow \infty$.
Using Equation \ref{eq:lower_bound_on_rho}, we can bound $v^{n_k}$ from above as follows: for the constant $C$ in Equation \ref{eq:lower_bound_on_rho},
\begin{equation*}
\begin{split}
    &\mathbb{E}[v^{n_k}(0, \xi)] = \mathbb{E}_\xi\bigg[ \int_0^T e^{-\beta t} \bigg\{ \tilde{r}^{n_k}_t(\tilde{X}^{n_k}_t) - \tau \mathcal{H}(\pi^{n_k}_t(\tilde{X}^{n_k}_t)) \bigg\} \ dt + e^{-\beta T}g(\tilde{X}^{n_k}_T)\bigg] \\
    & \qquad \leq \|r\|_\infty \min\{T, \beta^{-1}\} + e^{-\beta T} \|g\|_\infty - \tau C^{-1} \int_{Q} e^{-\beta t} \mathcal{H}(\pi^{n_k}_t(x)) \varphi_T(dt, dx) \\
    & \qquad < \mathbb{E}[v^0(0, \xi)].
\end{split}
\end{equation*}
for some $k$ large enough, where the second line uses the non-negativity of $\mathcal{H}$. However, this is a contradiction to the assumption that $v^0 \leq v^n$. Thus, setting $\Psi: \mathbb{R} \mapsto \mathbb{R}$ to be the convex function $\Psi(x) = x \ln x$, we see that
\begin{equation*}
    \sup_{n \in \mathbb{N}} \int_Q \mathcal{H}(\pi^n) \ d\varphi_T = \sup_{n \in \mathbb{N}} \int_{Q} \int_\mathcal{A} \Psi\bigg( \frac{d\pi^n}{d\mu}(a | t, x)\bigg) \mu(da) \varphi_T(dt, dx) < \infty.
\end{equation*}
\quad As a result of \cite[Theorem T22, page 19]{DM1966}, $\{\frac{d\pi^n}{d\mu}\}$ is uniformly integrable with respect to $\varphi_T \otimes \mu$.
By the Dunford-Pettis compactness theorem \cite[Theorem T23, page 20]{DM1966}, $\{\frac{d\pi^n}{d\mu}\}_n$ is compact in the topology of $\sigma(L^1, L^\infty)$ on $Q \times \mathcal{A}$ with respect to $\varphi_T \otimes \mu$, so there exists some $\pi: Q \mapsto \mathcal{P}(\mathcal{A})$ and a subsequence $\{n_k\}$ such that for all $\psi \in L^\infty(Q \times \mathcal{A}; \varphi_T \otimes \mu)$, $\int_{Q} \int_\mathcal{A} \frac{d\pi^{n_k}}{d\mu} \psi \ d\mu d\varphi_T \rightarrow \int_{Q} \int_\mathcal{A} \frac{d\pi}{d\mu} \psi \ d\mu d\varphi_T$. By choosing $\psi = \operatorname{sgn(\int_\mathcal{A} \frac{d\pi}{d\mu}} d\mu - 1)$ and using the definition of weak $L^1$, we get that $\pi \in \Pi$.
\end{proof}

The main place where $T < \infty$ is used in this paper is Equation \ref{eq:lower_bound_on_rho}, where $C$ depends on $T$ being finite. However, we can extend the results of this paper to the infinite horizon case by adding the requirement that $\beta > 0$ and by finding another positive, finite density $\varphi: [0, \infty) \times \mathbb{R}^d \mapsto (0, \infty)$ with respect to Lebesgue measure that plays the same role as $\varphi_T$ does in the case of $T < \infty$. 

\begin{lemma}\label{lemma:extension_to_infinite_horizon}
Let $T = \infty$. Then, there exists a finite density $\varphi$ absolutely continuous with respect to Lebesgue measure on $[0, \infty) \times \mathbb{R}^d$ such that the results of Theorem \ref{theorem:uniform_L1_entropy_bounds} hold with $\varphi_T$ replaced by $\varphi$.
\end{lemma}
\begin{proof}
Let $\Gamma: ([0, \infty) \times \mathbb{R}^d)^2 \mapsto \mathbb{R}$ be the fundamental solution of Equation \ref{eq:fokker_planck_Xn}, if $T = \infty$. By writing out \cite[Theorem 7]{Aro1968} more explicitly, there exist constants $C$ and $\alpha$, only depending on $C_0$ and $d$, such that for all $s, t \geq 0$ and $ |t - s| \leq 1$, 
\begin{equation}\label{eq:inf_horizon_aronson}
\Gamma(s, y; t, x) \geq \frac{1}{C (t-s)^{d/2}} e^{-\alpha |x-y|^2/(t-s)} = C^{-1} \bigg( \frac{\pi}{\alpha} \bigg)^{d/2} G_{(t-s)/2\alpha}(x-y),
\end{equation}
which can be shown to be bounded away from $0$ on any compact set in $Q$ in the same way as $\varphi_T$. Set $m = C^{-1}(\pi/\alpha_1)^{d/2}$; we will show that $\rho^n(t, \cdot) \geq m^{\lceil t \rceil} G_{t/2\alpha_1} \ast p_\xi$ by induction on $\lceil t \rceil \in (l, l+1]$ for $l \in \mathbb{N}$. Multiplying Equation \ref{eq:inf_horizon_aronson} by $p_\xi$, setting $s = 0$, and then integrating in $y$,
\begin{equation*}
    \rho^n(t, x) = \int_{\mathbb{R}^d} \Gamma(0, y; t, x) p_\xi(y) \ dy \geq m \big( G_{t/2\alpha} \ast p_\xi \big)(x).
\end{equation*}
This proves the base case. Now, let $t \in (l, l+1]$. By the induction hypothesis,
\begin{equation*}
\begin{split}
    & \rho^n(t, x) = \int_{\mathbb{R}^d} \Gamma(t-1, z; t, x) \rho^n(t-1, z) \ dz \\
    & \qquad \geq \int_{\mathbb{R}^d} m G_{(t - (t-1))/2\alpha_1}(x-z) \cdot m^{\lceil t-1 \rceil} (G_{(t-1)/2\alpha_1} \ast p_\xi)(z) \ dz \\
    & \qquad = m^{\lceil t \rceil} \int_{\mathbb{R}^d} G_{t/2\alpha_1} (z) p_\xi(x-z) \ dz = m^{\lceil t \rceil} \big(G_{t/2\alpha_1} \ast p_\xi \big)(x).
\end{split}
\end{equation*}
After setting $\varphi(t, x) = m^{\lceil t \rceil} e^{-\beta t} (G_{t/2\alpha} \ast p_\xi)(x)$, showing that the results of Theorem \ref{theorem:uniform_L1_entropy_bounds} still hold when $T = \infty$ follows the same steps. The reason that a factor of $e^{-\beta t}$ appears is to ensure integrability in time.
\end{proof}

Now, we prove a general result about the convergence of elements of $\Pi$. Loosely speaking, it says that if a sequence $\{\pi^n\}$ in $\Pi$ converges weakly to some element $\pi$ and if the potentials of $\pi^n$, denoted as $\Phi^n$, admit a strongly convergent subsequence along $\{n_k\}$ in a suitable $L^p$ space, then $\mathcal{H}(\pi^{n_k}) - \mathcal{H}(\pi)$, $D_{KL}(\pi \| \pi^{n_k})$, and $d_{TV}(\pi^{n_k}, \pi)$ vanish in $L^1$ as $k\to \infty$. In other words, weak convergence of $\{\pi^{n}\}$ can be upgraded to strong convergence.

\begin{lemma}\label{lemma:convergence_in_dKL_dTV}
Let $\nu \ll \operatorname{Lebesgue}$ be a finite, positive measure on $Q$, and let $p \in [1, \infty)$. For $n \in \mathbb{N}$, suppose $\pi^n: Q \mapsto \mathcal{P}(\mathcal{A})$ has a potential $\Phi^n(t, x, \cdot)$ for some $\Phi^n: Q \times \mathcal{A} \mapsto \mathbb{R}$ belonging to $L^p(L^\infty) = L^p(Q, \nu; L^\infty(\mathcal{A}, \mu))$.
Assume that $\sup_n \|\mathcal{H}(\pi^n)\|_{L^1(\nu)} < \infty$. 
Suppose that there exists some $\pi$ such that $\pi^n \rightharpoonup \pi$ in weak $L^1(Q \times \mathcal{A}, \nu \otimes \mu)$, and that there exists some $\Phi$ and a subsequence $\{n_k\}$ such that $\Phi^{n_k} \rightarrow \Phi$ in $L^p(L^\infty)$. 
Then there exists an unrelabeled subsequence $\{n_k\}$ such that:

\begin{enumerate}

\item $\mathcal{H}(\pi^{n_k})$ converges to $\mathcal{H}(\pi)$ in $L^1(\nu)$, and

\item $D_{KL}(\pi \| \pi^{n_k})$ and $d_{TV}(\pi^{n_k}, \pi)$  vanish in $L^1(\nu)$ and $L^p(\nu)$ respectively.

\end{enumerate}
\end{lemma}

\begin{proof}
Due to the lower-semicontinuity of $D_{KL}(\cdot \| \mu)$ with respect to the weak topology\footnote{While the lower-semicontinuity of KL divergence with respect to its first argument is usually stated for probability measures, not for measure-valued functions, this is permissible in this case because if $\nu$ is normalized, then $\nu \otimes \tfrac{d\pi^n}{d\mu}$ is is a probability measure.} and due to the assumption that $\pi^n \rightharpoonup \pi$ in weak $L^1$, we know that
\begin{equation}\label{eq:liminf_inequality}
    \liminf_{n \rightarrow \infty} \int_{Q} \mathcal{H}(\pi^n) \ d\nu \geq \int_{Q} \mathcal{H}(\pi) \ d\nu.
\end{equation}
We want to prove the opposite $\limsup$ inequality to show that $\int_Q \mathcal{H}(\pi^{n_k}) d\nu$ converges to $\int_Q \mathcal{H}(\pi) d\nu$. We can write for every $n \in \mathbb{N}$,
\begin{equation}\label{eq:pre_limsup_inequality}
\begin{split}
    &\int_{Q} \bigg\{ \mathcal{H}(\pi^n) - \mathcal{H}(\pi)\bigg\} \ d\nu = I^n_1 + I^n_2 - \int_{Q} D_{KL}(\pi \| \pi^n) \ d\nu, \text{ where } \\
    &\qquad I^n_1 = \int_{Q} \int_\mathcal{A} \Phi \ d(\pi^n - \pi) d\nu \text{ and } I^n_2 = \int_{Q} \int_\mathcal{A} \big( \Phi^n - \Phi \big) d(\pi^n - \pi) d\nu.
\end{split}
\end{equation}

To show that $|I^n_1| \rightarrow 0$, we use the fact that for any measure space and $p \geq 1$, $L^1 \cap L^\infty$ is dense in $L^p$, which implies that for every $\varepsilon > 0$, there exists some $f \in L^\infty(Q \times \mathcal{A}, \nu \otimes \mu)$ such that $\|\Phi - f\|_{L^p(Q \times \mathcal{A}, \nu \otimes \mu)} < \varepsilon$. Because $\nu \otimes \mu$ is a finite measure, $f$ is also an element of $L^1$. Thus, we can bound $I_1^n$ as follows:
\begin{equation}\label{eq:I1n_vanishes}
\begin{split}  
    &|I_1^n| \leq \bigg|\int_Q \int_\mathcal{A} \bigg( \frac{d\pi^n}{d\mu} - \frac{d\pi}{d\mu}\bigg) f d\mu d\nu \bigg| + \bigg| \int_Q \int_\mathcal{A} \bigg( \frac{d\pi^n}{d\mu} - \frac{d\pi}{d\mu}\bigg) (\Phi - f) d\mu d\nu \bigg| \\
    & \quad \leq \bigg| \int_Q \int_\mathcal{A} \bigg( \frac{d\pi^n}{d\mu} - \frac{d\pi}{d\mu}\bigg) f d\mu d\nu \bigg| + \int_Q \big\| (f - \Phi)(t, x, \cdot) \big\|_\infty d_{TV}(\pi^n, \pi) d\nu \\
    & \quad \leq \bigg| \int_Q \int_\mathcal{A} \bigg( \frac{d\pi^n}{d\mu} - \frac{d\pi}{d\mu}\bigg) f d\mu d\nu \bigg| + 2\varepsilon.
\end{split}
\end{equation}
The first integral vanishes as $n \rightarrow \infty$ due to $f$ belonging to $L^\infty$ and the weak convergence of $\pi^n$, so $I^{n_k}_1$ also vanishes as $k \rightarrow \infty$. We can show $|I^{n_k}_2| \rightarrow 0$ since
\begin{equation}\label{eq:I2nk_vanishes}
\begin{split}
    & |I_2^n|^p = \bigg| \int_{Q} \int_\mathcal{A} \bigg( \frac{d\pi^{n_k}}{d\mu} - \frac{d\pi}{d\mu} \bigg) \big( \Phi^{n_k} - \Phi \big) d\mu d\nu \bigg|^p \\
    & \qquad \leq \int_Q d_{TV}(\pi^{n_k}, \pi)^p \|(\Phi^{n_k} - \Phi)(t, x, \cdot)\|_{L^\infty(\mathcal{A})}^p \ d\nu \rightarrow 0,
\end{split}
\end{equation}
since $d_{TV} \leq 2$ and by the assumption that $\|\Phi^{n_k} - \Phi\|_{L^p(L^\infty)} \rightarrow 0$. Thus, taking $n$ to be $n_k$ in Equation \ref{eq:pre_limsup_inequality}, we find that
\begin{equation}\label{eq:limsup_inequality}
    \limsup_{k \rightarrow \infty} \int_{Q} \bigg\{ \mathcal{H}(\pi^{n_k}) - \mathcal{H}(\pi)\bigg\} \ d\nu \leq 2\varepsilon - \liminf_{k \rightarrow \infty} \int_{Q} D_{KL}(\pi \| \pi^{n_k}) \ d\nu \leq 2\varepsilon.
\end{equation}
Using Equations \ref{eq:liminf_inequality} and \ref{eq:limsup_inequality}, and rearranging Equation \ref{eq:pre_limsup_inequality} with $n = n_k$ so the places of $D_{KL}(\pi \| \pi^{n_k})$ and $\int_Q \mathcal{H}(\pi^{n_k}) - \mathcal{H}(\pi) d\nu$ are swapped, and then applying $\limsup_{k}$ to Equation \ref{eq:pre_limsup_inequality}, we can see that 
\begin{equation*}
    \int_Q \mathcal{H}(\pi^{n_k}) d\nu \rightarrow \int_Q \mathcal{H}(\pi) d\nu, \text{ and } D_{KL}(\pi \| \pi^{n_k}) \rightarrow 0 \text{ in } L^1(\nu).
\end{equation*}
Moreover, due to Pinsker's inequality, $d_{TV}(\pi^{n_k}, \pi) \rightarrow 0$ in $L^p(\nu)$ for $p \in [1, 2]$; we can prove the same statement for $p > 2$ by again using the fact that $d_{TV} \leq 2$, which proves the second item. To prove the first item, we note that after taking absolute values in Equation \ref{eq:pre_limsup_inequality}, we can write:
\begin{equation*}
\begin{split}
    &\int_{Q} \big| \mathcal{H}(\pi^{n_k}) - \mathcal{H}(\pi) \big| d\nu \leq  
    \int_{Q} D_{KL}(\pi \| \pi^{n_k}) d\nu + \int_{Q} d_{TV}(\pi^{n_k}, \pi) \|\Phi^{n_k}\|_{L^\infty(\mathcal{A})} d\nu
\end{split}
\end{equation*}
so by the previous discussion proving that $D_{KL}(\pi \| \pi^{n_k})$ and $d_{TV}(\pi^{n_k}, \pi)$ vanish as $k \rightarrow \infty$, we obtain the desired conclusion.
\end{proof}
\begin{corollary}\label{corollary:convergence_in_dKL_dTV_for_prox_iterates}
Assume that Assumptions \ref{assumption:divergent_step_sizes}--\ref{assumption:action_space_ref_measure} hold. If $\{\pi^n\}$ are the iterates of the proximal method (Equation \ref{eq:prox_method}), then Lemma \ref{lemma:convergence_in_dKL_dTV} applies to $\{\pi^n\}$, with $\nu = \varphi_T$ (or $\nu = \varphi$ if $T = \infty$). Moreover, for any compact set $\mathcal{K} \subseteq Q$, $d_{TV}(\pi^{n_k}, \pi)$ and $D_{KL}(\pi \| \pi^{n_k})$ vanish in $L^1(\mathcal{K})$.
\end{corollary}
\begin{proof}
Since the assumptions of Theorem \ref{theorem:uniform_L1_entropy_bounds} hold, we know $\sup_n \|\mathcal{H}(\pi^n)\|_{L^1(\varphi_T)}$ is finite. We can apply Lemma \ref{lemma:convergence_in_dKL_dTV} with $\nu = \varphi_T$ (in the case of $T = \infty$, $\nu = \varphi$). Now, we just need to verify that $\Phi^n$ has a subsequential limit in $L^p(L^\infty) = L^p(Q, \varphi_T; L^\infty(\mathcal{A}, \mu))$. For $l \in \mathbb{N}$, define $\omega^n_l = \prod_{l^\prime = l}^n (1 + \lambda_{l^\prime} \tau)^{-1}$ for $l \leq n$. Then,
\begin{equation*}
    \Phi^{n+1} = r \bigg( \sum_{l=0}^n \lambda_l \omega^n_l \bigg) + \bigg\langle b, \sum_{l=0}^n \lambda_l \omega^n_l \nabla v^l \bigg\rangle + \frac{1}{2}\operatorname{tr}\bigg( \sigma \sigma^T \sum_{l=0}^n \lambda_l \omega^n_l \nabla^2 v^l \bigg) + \omega^n_0 \Phi^0.
\end{equation*}
Let $u^{n+1} = \sum_{l = 0}^n \lambda_l \omega^n_l v^l$. Notice that $\omega^n_{l+1} - \omega^n_l = \tau \lambda_l \omega^n_l$; telescoping $\sum_{l = 0}^n \lambda_l \omega^n_l$ and using the convention of an empty product equaling $1$ yields that
\begin{equation}\label{eq:EMA_weights_sum_closed_form}
    \sum_{l=0}^n \lambda_l \omega^n_l = \tau^{-1} \sum_{l=0}^n \big( \omega^n_{l+1} - \omega^n_l \big)= \frac{1 - \omega^n_0}{\tau}.
\end{equation}
Using Assumption \ref{assumption:divergent_step_sizes} and the elementary inequality that $\ln(1+x) \geq x/(x+1)$ for $x > -1$, we additionally find that for any pair of natural numbers $N < n$,
\begin{equation*}
    \ln \omega^n_N = -\sum_{l = N}^n \ln(1 + \lambda_l \tau) \leq -\tau \sum_{l=N}^n \frac{\lambda_l}{1+\lambda_l \tau} \rightarrow -\infty.
\end{equation*}
Therefore, for all fixed $N \in \mathbb{N}$, $\omega^n_N \rightarrow 0$ as $n \rightarrow \infty$.

\quad Because $\sum_{l=0}^n \lambda_l \omega^n_l \uparrow \tau^{-1}$, and because of Lemma \ref{theorem:uniform_bounds_value_fctn_entropy}, $u^n$ is uniformly bounded in $C^{1+\alpha/2, 2+\alpha}(Q)$, and by Arzel\`{a}-Ascoli, there exists some $u \in C^{1+\alpha/2, 2+\alpha}(Q)$ and an unrelabeled subsequence $\{n_k\}$ such that $u^{n_k} \rightarrow u$ uniformly on compacts in $Q$. Moreover, by an application of the dominated convergence theorem, $u^{n_k} \rightarrow u$, $\nabla u^{n_k} \rightarrow \nabla u$, $\nabla^2 u^{n_k} \rightarrow \nabla^2 u$, and $\partial_t u^{n_k} \rightarrow \partial_t u$ in $L^p(\varphi_T)$ for all $p \in [1, \infty)$. Define $\Phi:Q \times \mathcal{A} \mapsto \mathbb{R}$ pointwise by $\Phi = \tau^{-1} r + \langle b, \nabla u \rangle + \frac{1}{2}\operatorname{tr}(\sigma \sigma^T \nabla^2 u)$, so that for all $p \in [1, \infty)$,
\begin{equation}\label{eq:subseq_convergence_of_Phi}
\begin{split}
    &\bigg\{ \int_{Q} \| (\Phi^{n_k} - \Phi)(t, x, \cdot) \|_{L^\infty(\mathcal{A})}^p \varphi_T(dt, dx) \bigg\}^{1/p} \leq \frac{\omega^{n_k}_0 \|r\|_\infty \min\{T, \beta^{-1}\}}{\tau}  \\
    & \qquad + \omega^{n_k}_0 \|\Phi^0\|_{L^p(L^\infty)} + C_0( \|\nabla u^{n_k} - \nabla u\|_{L^p(\varphi_T)} + \|\nabla^2 u^{n_k} - \nabla^2 u\|_{L^p(\varphi_T)}).
\end{split}
\end{equation}
Hence, as $k \rightarrow \infty$, $\Phi^{n_k}$ converges to $\Phi$ in $L^p(L^\infty)$. Finally, because $\varphi_T$ and $\varphi$ are bounded away from $0$ on any compact set $\mathcal{K} \subseteq Q$, $d_{TV}(\pi^{n_k}, \pi^\ast)$ and $D_{KL}(\pi^\ast \| \pi^{n_k})$ vanish in $L^1(\mathcal{K})$.
\end{proof}
\begin{corollary}\label{corollary:lp_convergence_entropies}
Let $\{\pi^n\}$ be the iterates of Algorithm \ref{alg:prox}. Under the assumptions of Corollary \ref{corollary:convergence_in_dKL_dTV_for_prox_iterates}, due to the uniform $C^{\alpha/2, \alpha}(Q)$ bounds on $\mathcal{H}(\pi^n)$ from Theorem \ref{theorem:uniform_bounds_value_fctn_entropy} and due to Corollary \ref{corollary:convergence_in_dKL_dTV_for_prox_iterates}, $\mathcal{H}(\pi^{n_k})$ converges to $\mathcal{H}(\pi)$ in $L^p(\varphi_T)$ for $p \in [1, \infty)$. Likewise, if $T = \infty$, $\varphi_T$ can be replaced by $\varphi$.
\end{corollary}

\begin{remark}\label{remark:limit_of_prox_iterates_is_holder}
The subsequence $\{\pi^{n_k}\}$ from Theorem \ref{theorem:uniform_L1_entropy_bounds} satisfies the assumptions of Lemma \ref{supplementary_lemma:limit_of_policies_is_holder} due to Theorem \ref{theorem:uniform_bounds_value_fctn_entropy} and an argument similar to that of Lemma \ref{lemma:holder_regularity_of_policy_b_sigma_r_entropy} but for continuity with respect to $\omega_{\mathcal{K}}$ in the $a$ variable. Thus, we can apply Lemma \ref{supplementary_lemma:limit_of_policies_is_holder} to $\{\pi^{n_k}\}$ to show that the limit of an unrelabeled subsequence of $\{\pi^{n_k}\}$ with respect to weak $L^1(\varphi_T \otimes \mu)$ belongs to $C^{\alpha/2, \alpha}(Q)$, uniformly in $a \in \mathcal{A}$, in the sense of Lemma \ref{lemma:holder_regularity_of_policy_b_sigma_r_entropy}. If $T = \infty$, then $\varphi_T$ is replaced by $\varphi$ as usual.
\end{remark}

\subsection{Convergence of the entire sequences of policies and value functions}\label{subsec:convergence_of_entire_seq}

For the rest of this section, we assume that Assumptions \ref{assumption:divergent_step_sizes}--\ref{assumption:action_space_ref_measure} hold. We show that the function $v$ from Corollary \ref{corollary:uniqueness_of_holder_limit} satisfies the PDE for the limit $\pi$ from Theorem \ref{theorem:uniform_L1_entropy_bounds} (Lemma \ref{lemma:vals_of_holder_limit_satisfies_correct_PDE}). Moreover, we verify that $\pi$ is in fact $\pi^\ast$ by showing that the potentials of $\pi^n$ converge to that of $\pi^\ast$ in an appropriate sense (Theorem \ref{theorem:full_sequence_convergence_to_optimizer}).

\begin{lemma}\label{lemma:vals_of_holder_limit_satisfies_correct_PDE}
The function $v \in C^{1+\alpha/2, 2+\alpha}(Q)$ from Corollary \ref{corollary:uniqueness_of_holder_limit} satisfies the following PDE in the classical sense:
\begin{equation}\label{eq:PDE_for_limiting_policy}
\begin{cases}
    -\partial_t v = \mathbb{E}_{a \sim \pi}[r(\cdot, a) + \mathcal{L}^a v] - \tau \mathcal{H}(\pi) - \beta v & (t, x) \in [0, T) \times \mathbb{R}^d \\
    v(T, \cdot) = g & x \in \mathbb{R}^d.
\end{cases}
\end{equation}
That is, $v$ is the value function of $\pi$, where $\pi$ is as in Theorem \ref{theorem:uniform_L1_entropy_bounds}. If $T = \infty$, then $[0, T) \times \mathbb{R}^d$ is replaced by $[0, \infty) \times \mathbb{R}^d$ in Equation \ref{eq:PDE_for_limiting_policy}.
\end{lemma}
\begin{proof}
Let $\{n_k\}$ be a subsequence depending on the subsequences from Remark \ref{remark:limit_of_prox_iterates_is_holder} and Theorem \ref{theorem:uniform_L1_entropy_bounds}. Note that because $d_{TV}(\pi^{n_k}, \pi)$ vanishes in $L^p(\varphi_T)$, or in $L^p(\varphi)$ if $T = \infty$, we can show that for every compact set $\mathcal{K} \subseteq Q$,
\begin{equation*}
\begin{split}
    &\big\| \operatorname{tr}\big( \tilde{\Sigma}^{n_k} \nabla^2 v^{n_k} \big) - \operatorname{tr}\big( \tilde{\Sigma}^\pi \nabla^2 v \big) \big\|_{L^p(\mathcal{K}; \varphi_T)} \leq \sup_n \|\nabla^2 v^n\|_\infty \|d_{TV}(\pi^{n_k}, \pi)\|_{L^p(\mathcal{K}; \varphi_T)} \\
    & \qquad \qquad + \sup_{a \in \mathcal{A}}\|\Sigma(\cdot, a)\|_\infty \|\nabla^2 v^{n_k} - \nabla^2 v\|_{L^p(\mathcal{K}; \varphi_T)} \rightarrow 0,
\end{split}
\end{equation*}
where the second term vanishes as $k \rightarrow \infty$ due to the dominated convergence theorem applied to $\nabla^2 v^n$. $\langle \tilde{b}^{n_k}, \nabla v^{n_k} \rangle - \langle \tilde{b}^\pi, \nabla v \rangle$ and $\tilde{r}^{n_k} - \tilde{r}^\pi$ vanish in $L^p(\mathcal{K}, \varphi_T)$ by the same argument. By Corollary \ref{corollary:lp_convergence_entropies}, $\mathcal{H}(\pi^{n_k})$ converges to $\mathcal{H}(\pi)$ in $L^p(\mathcal{K}, \varphi_T)$ too. Recalling Corollary \ref{corollary:convergence_in_dKL_dTV_for_prox_iterates}, the definition of $\mathcal{L}$ from Equation \ref{eq:generator_def}, and that $\partial_t v^{n_k} \rightarrow \partial_t v$ locally uniformly, we see that
\begin{equation*}
\begin{split}
    &0 = \partial_t v^{n_k} + \tilde{r}^{n_k} - \tau \mathcal{H}(\pi^{n_k}) + \langle \tilde{b}^{n_k}, \nabla v^{n_k} \rangle + \frac{1}{2}\operatorname{tr}(\tilde{\Sigma}^{n_k} \nabla^2 v^{n_k}) - \beta v^{n_k} \\
    & \qquad \rightarrow \partial_t v + \tilde{r}^\pi - \tau \mathcal{H}(\pi) + \langle \tilde{b}^\pi, \nabla v \rangle + \frac{1}{2}\operatorname{tr}(\tilde{\Sigma}^\pi \nabla^2 v) - \beta v
\end{split}
\end{equation*}
in $L^p(\mathcal{K}, \varphi_T)$. However, the LHS of the equation above is always $0$, due to Lemma \ref{lemma:holder_estimates_value_scale_discount}, and $v(T, \cdot) = g$ if $T < \infty$. Since the RHS is continuous and is $0$ $\varphi_T$-a.e., which is equivalent to Lebesgue-a.e. (because $\operatorname{supp}(\varphi_T) = Q$; see Assumption \ref{assumption:initial_condition} and the definition of $\varphi_T$ after Equation \ref{eq:lower_bound_on_rho}), it must be $0$ for all $(t, x) \in Q$. Thus, as $\mathcal{K}$ was arbitrary, $v$ satisfies Equation \ref{eq:PDE_for_limiting_policy}, which is the PDE for the value function of $\pi$. 

Due to Remark \ref{remark:limit_of_prox_iterates_is_holder} and Lemma \ref{lemma:holder_regularity_of_policy_b_sigma_r_entropy}, the coefficients $\tilde{\Sigma}^\pi$, $\tilde{b}^\pi$, and $\tilde{r}^\pi - \tau \mathcal{H}(\pi)$ belong to their own respective $C^{\alpha/2, \alpha}(Q)$ spaces, so there exists a unique solution $v^\pi \in C^{1+\alpha/2, 2+\alpha}(Q)$ to Equation \ref{eq:PDE_for_limiting_policy}. Since $v \in C^0$, we have $v = v^\pi$ pointwise.
\end{proof}

\begin{theorem}\label{theorem:full_sequence_convergence_to_optimizer}
Recall that the potential of $\pi^\ast$ is $\Phi^\ast = \tau^{-1} H^\ast$. For $p \in [1, \infty)$, $\Phi^n$ converges to $\Phi^\ast$ with respect to the metric of $L^p(L^\infty) = L^p(Q, \varphi_T; L^\infty(\mathcal{A}, \mu))$. If $T = \infty$, then $\varphi_T$ is replaced by $\varphi$. To be specific, 
\begin{equation*}
    \|\Phi^n - \Phi^\ast\|_{L^p(L^\infty)} = \bigg\{ \int_Q \|(\Phi^n - \Phi^\ast)(t, x, \cdot)\|_{L^\infty(\mathcal{A}; \mu)}^p \ \varphi_T(dt, dx) \bigg\}^{1/p} \rightarrow 0
\end{equation*}
as $n \rightarrow \infty$. Moreover, $v^\pi = v^\ast$. Finally, since $\varphi_T$ and $\varphi$ are bounded from below on compacts, this can also be read as convergence in local $L^1$ w.r.t. Lebesgue measure.
\end{theorem}
\begin{proof}

Set $\tilde{\Phi} = \tau^{-1} H^\pi$. From Corollary \ref{corollary:uniqueness_of_holder_limit}, we know that $v^n$ converges to $v$ in $C^{1+\alpha/2, 2+\alpha}(Q)$ uniformly on compact sets. This can be used to show that $\{\Phi^n\}$ converges in the same topology to $\tilde{\Phi}$. Let $\mathcal{K} \subseteq Q$ be a compact set. Recalling Equation \ref{eq:prox_method} and \ref{eq:EMA_weights_sum_closed_form} and $u^{n+1} = \sum_{l=0}^n \lambda_l \omega^n_l v^l$, for each $n \in \mathbb{N}$, we can bound the maximum difference of $\Phi^{n+1}$ and $\tilde{\Phi}$ on $\mathcal{K} \times \mathcal{A}$ as follows: for some constant $C$ depending on $C_0$,
\begin{equation*}
\begin{split}
    & \sup_{a \in \mathcal{A}} \|\tilde{\Phi} - \Phi^{n+1}\|_{C^0(\mathcal{K})} \leq C \bigg\{ \frac{\omega^n_0}{\tau} \big( \|\nabla v^\pi\|_{C^0(\mathcal{K})} + \|\nabla^2 v^\pi\|_{C^0(\mathcal{K})} + \|r\|_\infty \big) \\
    & \quad + \bigg\| \frac{\nabla v^\pi}{\tau} - \nabla u^{n+1} \bigg\|_{C^0(\mathcal{K})} + \bigg\| \frac{\nabla^2 v^\pi}{\tau} - \nabla^2 u^{n+1} \bigg\|_{C^0(\mathcal{K})} \bigg\} + \omega^n_0 \sup_{a \in \mathcal{A}} \|\Phi^0\|_{C^0(\mathcal{K})}.
\end{split}
\end{equation*}

Because of the proof after Equation \ref{eq:EMA_weights_sum_closed_form} that $\omega^n_N \rightarrow 0$ , we can show that
\begin{equation*}
    \frac{1}{\tau} = \lim_n \sum_{l=0}^n \lambda_l \omega^n_l = \lim_n \bigg( \sum_{l=0}^{N-1} \lambda_l \omega^n_l \bigg) \omega^n_N + \lim_n \sum_{l=N}^n \lambda_l \omega^n_l = \lim_n \sum_{l=N}^n \lambda_l \omega^n_l.
\end{equation*}
Let $\varepsilon > 0$ be arbitrary, and let $N$ be such that for all $n \geq N$, $\|\nabla v^n - \nabla v^\pi\|_{C^0(\mathcal{K})}$ is less than $\varepsilon$ (which exists due to Corollary \ref{corollary:uniqueness_of_holder_limit}). Then, as $n \rightarrow \infty$,
\begin{equation*}
\begin{split}
    &\bigg\| \frac{\nabla v^\pi}{\tau} - \nabla u^{n+1} \bigg\|_{C^0(\mathcal{K})} \leq \omega^n_0 \|\nabla v^\pi\|_{C^0(\mathcal{K})} + \bigg( \sum_{l=0}^{N-1} + \sum_{l=N}^n \bigg) \lambda_l \omega^n_l \|\nabla v^\pi - \nabla v^l\|_{C^0(\mathcal{K})} \\
    & \qquad \leq \omega^n_0 \|\nabla v^\pi\|_{C^0(\mathcal{K})} + \max_{l = 0, \ldots, N-1} \bigg\{ \|\nabla v^\pi - \nabla v^l \|_{C^0(\mathcal{K})} \bigg\} \frac{\omega^n_N}{\tau} + \varepsilon \sum_{l=N}^n \lambda_l \omega^n_l \rightarrow \frac{\varepsilon}{\tau}.
\end{split}
\end{equation*}
The same argument shows that $\nabla^2 u^{n+1}$ converges to $\tau^{-1} \nabla^2 v^\pi$ in $C^0(\mathcal{K})$. Therefore, $\Phi^n$ converges to $\tilde{\Phi}$ in $C^0(Q)$, uniformly on compacts. By the dominated convergence theorem, $\Phi^n$ converges to $\tilde{\Phi}$ in $L^1(\varphi_T)$. Now, we want to show that $\tilde{\Phi} = \Phi^\pi$, the potential of $\pi$ from Corollary \ref{corollary:convergence_in_dKL_dTV_for_prox_iterates}. From \cite[footnote 5]{TZ24}, and denoting $\tilde{\pi}(a | t, x)$ to be $Z_{\tilde{\pi}}^{-1}(t, x) \exp(\tilde{\Phi}(t, x, a))$ with $Z_{\tilde{\pi}}(t, x)$ being $\int_\mathcal{A} \exp(\tilde{\Phi}(t, x, a)) \mu(da)$, we can bound $d_{TV}(\pi^n, \tilde{\pi})$ integrated over $\varphi_T$:
\begin{equation}
\begin{split}
    &\int_{Q} d_{TV}(\pi^n, \tilde{\pi}) \ d\varphi_T \leq \int_{Q} Z_{\tilde{\pi}}^{-1}(t, x) \exp\bigg( \sup_a \max\big\{\Phi^n, \tilde{\Phi}\big\} (t, x, a)\bigg) \\
    & \qquad \qquad \cdot \|(\Phi^n - \tilde{\Phi})(t, x, \cdot)\|_{L^1(\mathcal{A}; \mu)} \varphi_T(dt, dx) \\
    & \qquad \leq e^{3C} \bigg\{ \int_{Q} \|(\Phi^n - \tilde{\Phi})(t, x, \cdot)\|_{L^\infty(\mathcal{A}; \mu)}^p \varphi_T(dt, dx)\bigg\}^{1/p},
\end{split}
\end{equation}
for some $C$ depending only on $\sup_n \|v^n\|_{1+\alpha/2, 2+\alpha}$. But because Corollary \ref{corollary:convergence_in_dKL_dTV_for_prox_iterates} provides a subsequence $\{\pi^{n_k}\}$ that converges to $\pi$, based on the uniqueness of strong $L^1(\varphi_T \otimes \mu)$ limits, we conclude that $\pi^n \rightarrow \pi$ and that $\tilde{\pi} = \pi$ in $L^1(\varphi_T \otimes \mu)$ (indeed, recall that the support of $\varphi_T \otimes \mu$ is $Q \times \mathcal{A}$, due to Assumptions \ref{assumption:initial_condition} and \ref{assumption:action_space_ref_measure}). Because the potential of $\pi$ is $\tau^{-1} H^\pi$, $\pi$ equals $\pi^\ast$ $(\varphi_T \otimes \mu)$-a.e., for instance, by \cite[Equation 1.8]{TWZ25}, it follows that $v^\ast = v^\pi$.
\end{proof}

\begin{remark}
The parts of Theorem \ref{theorem:full_sequence_convergence_to_optimizer} proving that $\nabla u^n$ (resp. $\nabla^2 u^n$) converges to $\tau^{-1} \nabla v^\pi$ (resp. $\tau^{-1} \nabla^2 v^\pi$) in $C^0(\mathcal{K})$ suggests that we could set $\tau^{-1}v^\pi$ to be the limit of $u^n$ in Corollary \ref{corollary:convergence_in_dKL_dTV_for_prox_iterates}, instead of using Arzel\`{a}-Ascoli, allowing us to skip Lemma \ref{lemma:vals_of_holder_limit_satisfies_correct_PDE} and the part of Theorem \ref{theorem:full_sequence_convergence_to_optimizer} proving that $\tau^{-1} v^\pi$ is the limit of $u^n$. However, the proof of Theorem \ref{theorem:full_sequence_convergence_to_optimizer} needed the fact that $v = v^\pi$, shown in Lemma \ref{lemma:vals_of_holder_limit_satisfies_correct_PDE}, which itself depends on Corollary \ref{corollary:convergence_in_dKL_dTV_for_prox_iterates}, so this shortcut would have been circular.
\end{remark}

\section{Rates of convergence}\label{sec:rates_of_convergence}
Below, we assume that Assumptions \ref{assumption:divergent_step_sizes}--\ref{assumption:action_space_ref_measure} hold. Lemma \ref{lemma:square_summable_step_sizes_bounds_series_dKL} cannot be easily derived from the ascent lemma (Lemma \ref{lemma:ascent_lemma}) because in the proof of Lemma \ref{lemma:ascent_lemma}, we needed to integrate each term over $\tilde{X}^{n+1}$, not $\tilde{X}^\ast$, and without Assumption \ref{assumption:finite_modulus_of_score}, we do not see an easy way to change measures. This is one of the major differences with mirror descent in the classical setting. We then prove the rates of convergence of Algorithm \ref{alg:prox} under either Assumption \ref{assumption:square_summable_step_sizes} or \ref{assumption:finite_modulus_of_score}.

\begin{lemma}\label{lemma:square_summable_step_sizes_bounds_series_dKL}
    Under Assumptions \ref{assumption:divergent_step_sizes}--\ref{assumption:square_summable_step_sizes}, there exists some constant $C$ depending on $C_0$, $d$, $\alpha$, $\tau$, and $\Phi^0$ such that for all $(t, x) \in Q$,
    \begin{equation*}
        \sum_{n=0}^\infty \mathbb{E}_x \bigg[ \int_t^T e^{-\beta(s - t)} D_{KL}(\pi^n \| \pi^{n+1})(s, \tilde{X}^\ast_s) ds \bigg] \leq C \sum_{n=0}^\infty \bigg( \frac{\lambda_n}{1 + \lambda_n \tau} \bigg)^2.
    \end{equation*}
    If $T = \infty$, then $\beta$ must be positive.
\end{lemma}
\begin{proof}

Let $d\pi^{n, (u)} \propto \exp(u\Phi^n + (1 - u)\Phi^{n+1}) d\mu$ for $u \in [0, 1]$. After changing the order of integration in \cite[Theorem 3]{Maur12}, we can write:
\begin{equation}\label{eq:dKL_as_integrated_variance}
    D_{KL}(\pi^n \| \pi^{n+1}) = \int_0^1 (1 - u) \operatorname{Var}_{\pi^{n, (u)}} (\Phi^{n+1} - \Phi^n) du.
\end{equation}
From Equation \ref{eq:prox_method}, we can write $\Phi^{n+1} - \Phi^n = \lambda_n (1 + \lambda_n \tau)^{-1}(H^n - \tau \Phi^n)$, and thus:
\begin{equation*}
    H^n - \tau \Phi^n = \omega^n_0(r - \tau \Phi^0) + \langle b, \nabla v^n - \tau \nabla u^n \rangle + \frac{1}{2}\operatorname{tr} \big(\Sigma (\nabla^2 v^n - \tau \nabla^2 u^n)\big),
\end{equation*}
and each of these 3 terms is uniformly bounded in $Q \times \mathcal{A}$. Indeed, recall from the proof of Theorem \ref{theorem:full_sequence_convergence_to_optimizer} that $\nabla u^n \rightarrow \tau^{-1} \nabla v^\pi$ and that $\nabla v^n \rightarrow \nabla v^\pi$ locally uniformly; similarly for $\nabla u^n$ and $\nabla^2 u^n$. Therefore, Equation \ref{eq:dKL_as_integrated_variance} can be rewritten as:
\begin{equation*}
    D_{KL}(\pi^n \| \pi^{n+1}) = \bigg( \frac{\lambda_n}{1 + \lambda_n \tau} \bigg)^2 \int_0^1 (1 - u) \operatorname{Var}_{\pi^{n, (u)}}(H^n - \tau \Phi^n) du.
\end{equation*}
Since the integrand is bounded uniformly on $Q \times \mathcal{A}$ by the preceding argument and due to Assumption \ref{assumption:square_summable_step_sizes}, after multiplying by $e^{-\beta(s - t)}$ and applying $\mathbb{E}_{\tilde{X}^\ast_t = x}[\cdot]$, the conclusion follows.
\end{proof}

\begin{theorem}\label{theorem:rates_of_convergence}
There exist constants $C = C(C_0, d, \alpha, \tau, \beta, \xi, \Phi^0, \sum_n \lambda_n^2)$ and $C^\prime= C(C_0, d, \alpha, \tau, \beta, \xi, \Phi^0)$ independent of $N$ such that for $N \in \mathbb{N}$:
\begin{enumerate}

\item Under Assumption \ref{assumption:square_summable_step_sizes}, for all $(t, x) \in Q$,
\begin{equation*}
    \mathbb{E}_x \bigg[ \int_t^T e^{-\beta(s-t)} D_{KL}(\pi^\ast \| \pi^N)(s, \tilde{X}^\ast_s) \ ds \bigg] \leq C \exp \bigg(- \sum_{n=0}^{N-1} \frac{\lambda_n \tau}{1+\lambda_n \tau}\bigg).
\end{equation*}

\item Under Assumption \ref{assumption:finite_modulus_of_score}, and if $T < \infty$,
\begin{equation*}
    \mathbb{E}_\xi \bigg[ \int_0^T e^{-\beta t} D_{KL}(\pi^\ast \| \pi^N)(t, \tilde{X}^\ast_t) \ dt \bigg] \leq C^\prime \exp \bigg(- \sum_{n=0}^{N-1} \frac{\lambda_n \tau}{1+\lambda_n \tau}\bigg).
\end{equation*}

\end{enumerate}
\end{theorem}
\begin{proof}
From the performance-difference lemma (Lemma \ref{supplementary_lemma:performance_difference_lemma}) and from Equation \ref{eq:prox_method}, for every $(t, x) \in Q$, 
\begin{equation}\label{eq:pd_btwn_pi_n_pi_star_in_terms_of_update}
\begin{split}
    &v^n(t, x) - v^\ast(t, x) - \tau \mathbb{E}_x \bigg[ \int_t^T e^{-\beta(s - t)} D_{KL}(\pi^\ast \| \pi^n)(s, \tilde{X}^\ast_s) \ ds \bigg] \\
    & \ = \frac{\lambda_n \tau + 1}{\lambda_n} \mathbb{E}_x \bigg[ \int_t^T e^{-\beta(s - t)} \int_\mathcal{A} \ln \frac{d\pi^{n+1}}{d\pi^n}(a_s | s, \tilde{X}^\ast_s) (\pi^n - \pi^\ast)(da_s | s, \tilde{X}^\ast_s) \ ds \bigg]
\end{split}
\end{equation}
By a kind of three-point identity\footnote{This is proven by calculation. The three measures do not need to be iterates of the proximal method, but in the only occurrence of this identity, the arguments are $\pi^{n+1}$, $\pi^n$, and $\pi^\ast$.}, for all $(t, x) \in Q$ and $n \in \mathbb{N}$, 
\begin{equation}\label{eq:three_point_identity}
\begin{split}
    & D_{KL}(\pi^\ast \| \pi^{n+1})(t, x) - D_{KL}(\pi^\ast \| \pi^n)(t, x) - D_{KL}(\pi^n \| \pi^{n+1})(t, x) \\
    & \qquad = \int_\mathcal{A} \ln \bigg( \frac{d\pi^{n+1}}{d\pi^n}(a | t, x) \bigg) (\pi^n - \pi^\ast)(da | t, x).
\end{split}
\end{equation}
Set $D_n = \mathbb{E}_x[ \int_t^T e^{-\beta(s - t)} D_{KL}(\pi^\ast \| \pi^n)(s, \tilde{X}^\ast_s) \ ds]$. Substituting Equation \ref{eq:three_point_identity} into Equation \ref{eq:pd_btwn_pi_n_pi_star_in_terms_of_update}, rearranging, and using Equation \ref{eq:prox_method},
\begin{equation*}
\begin{split}
    & D_{n+1} - D_n= \mathbb{E}_x \bigg[ \int_t^T e^{-\beta(s - t)}D_{KL}(\pi^n \| \pi^{n+1})(s, \tilde{X}^\ast_s) \ ds \bigg]  \\
    & \qquad \qquad + \frac{\lambda_n}{1 + \lambda_n \tau} \bigg\{ (v^n - v^\ast)(t, x) - \tau \mathbb{E}_x \bigg[ \int_t^T e^{-\beta(s - t)} D_{KL}(\pi^\ast \| \pi^n)(s, \tilde{X}^\ast_s) \ ds \bigg]\bigg\}.
\end{split}
\end{equation*}
Now, summing the equation above from $n = 0, \ldots, N-1$ and using the fact that $v^n \leq v^\ast$ for all $n$ and $(t, x) \in Q$, we get:
\begin{equation}\label{eq:before_bounding_consec_KL}
\begin{split}
     & D_N - D_0 \leq \sum_{n=0}^{N-1} \bigg\{\mathbb{E}_x \bigg[ \int_t^T e^{-\beta(s - t)} D_{KL}(\pi^n \| \pi^{n+1})(s, \tilde{X}^\ast_s) ds \bigg] - \frac{\lambda_n \tau}{1 + \lambda_n \tau} D_n \bigg\}.
\end{split}
\end{equation}
By using Lemma \ref{lemma:square_summable_step_sizes_bounds_series_dKL}, we can bound the first series on the RHS of Equation \ref{eq:before_bounding_consec_KL} by some constant $C = C(C_0, d, \alpha, \tau, \beta, \xi, \Phi^0, \sum_n \lambda_n^2)$ independent of $n$. Then, we can apply Gr\"onwall's inequality for sequences to $\{D_n\}_{n=0}^\infty$ to prove the first item.

We now prove the second item. Under Assumption \ref{assumption:finite_modulus_of_score}, from Lemma \ref{lemma:rho_pi_equivalent_to_varphi}, there exist constants $C_1$ and $C_2$ that are independent of $n$ such that $\rho^\ast \leq C_1 \varphi_T \leq C_2 \rho^n$. Due to Corollary \ref{corollary:needed_for_applying_finite_modulus_score}, there exists a constant $C^\prime = C^\prime(C_0, d, \alpha, \tau, \beta, \xi, \Phi^0)$ such that 
\begin{equation}\label{eq:bound_series_consec_KL}
    \sum_{n=0}^{N-1} \mathbb{E}_\xi \bigg[ \int_0^T e^{-\beta s} D_{KL}(\pi^n \| \pi^{n+1})(s, \tilde{X}^\ast_s) \ ds \bigg] \leq C^\prime \mathbb{E}\big[ (v^\ast - v^0)(0, \xi)\big].
\end{equation}
Absorbing $\mathbb{E}\big[ (v^\ast - v^0)(0, \xi)\big]$ into the constant $C^\prime$, taking $(t, x) = (0, \xi)$, and then taking expectations with respect to $\xi$ in Equation \ref{eq:before_bounding_consec_KL}, we can prove the second item by another an application of Gr\"onwall's inequality for sequences.
\end{proof}

In the case of part (1) of Theorem \ref{theorem:rates_of_convergence}, the fastest rate that the RHS can vanish is $\mathcal{O}(\exp(-\sqrt{N}))$, which yields the promised superpolynomial (but subexponential) convergence rate. In Lemma \ref{supplementary_lemma:rm_step_sizes}, we show how to construct a sequence of sequences of step sizes such that their partial sums up to $N$ converge to $\mathcal{O}(\sqrt{N})$ for each $N \in \mathbb{N}$.

\begin{corollary}\label{corollary:value_fctn_convergence_rates}
Under Assumption \ref{assumption:square_summable_step_sizes}, for a constant $C$ with the same dependencies as in Theorem \ref{theorem:rates_of_convergence}(1),
\begin{equation*}
    \|v^\ast - v^N\|_\infty \leq C(1 + \tau) \exp \bigg( -\frac{\tau}{2} \sum_{n=0}^{N-1} \frac{\lambda_n}{1 + \lambda_n \tau} \bigg)
\end{equation*}
for all $N \in \mathbb{N}$. Under Assumption \ref{assumption:finite_modulus_of_score}, the LHS is replaced by $\|(v^\ast - v^N)(0, \cdot)\|_{L^1(p_\xi)}$, and $C$ is replaced by a constant $C^\prime$, with the same dependencies as the $C^\prime$ in Theorem \ref{theorem:rates_of_convergence}(2).
\end{corollary}
\begin{proof}
Write $f^\ast = \tilde{r}^\ast - \tau \mathcal{H}(\pi^\ast)$ and $f^n = \tilde{r}^n - \tau \mathcal{H}(\pi^n)$. Denote $C$ to be a constant larger than $C_0$ and $\sup_n \|v^n\|_{1+\alpha/2, 2+\alpha}$. Recalling Equations \ref{eq:difference_of_entropies} and \ref{eq:generator_def}, for every $(s, x) \in Q$, we can write
\begin{equation*}
\begin{split}
    &|f^\ast - f^n| \leq C \big( (1 + \tau) d_{TV}(\pi^\ast, \pi^n) + \tau D_{KL}(\pi^\ast \| \pi^n) \big), \text{ and } \\
    & \big|(\tilde{\mathcal{L}}^n - \tilde{\mathcal{L}}^\ast) v^n\big| \leq C \big( \|b\|_\infty + \frac{1}{2}\|\Sigma\|_\infty \big) d_{TV}(\pi^\ast, \pi^n).
\end{split}
\end{equation*}
Applying It\^{o}'s lemma to $e^{-\beta(s - t)} v^n(s, \tilde{X}^\ast_s)$ on $[t, T]$, substituting the previous two expressions, and then using Theorem \ref{theorem:rates_of_convergence} and Pinsker's inequality, we can bound the difference between $v^\ast$ and $v^N$ for every $N \in \mathbb{N}$ as:
\begin{equation*}
\begin{split}
    &(v^\ast - v^N)(t, x) = \mathbb{E}_x \bigg[ \int_t^T e^{-\beta(s - t)}\big( (f^\ast - f^N) + (\tilde{\mathcal{L}}^n - \mathcal{L}^\ast)v^N \big)(s, \tilde{X}^\ast_s)ds \bigg] \\
    & \qquad \leq C (1 + \tau)\mathbb{E}_x \bigg[\int_t^T e^{-\beta(s - t)} \big( d_{TV}(\pi^\ast, \pi^N) + D_{KL}(\pi^\ast \| \pi^N) \big)(s, \tilde{X}^\ast_s) ds\bigg] \\
    & \qquad \leq C (1 + \tau)\exp\bigg( -\frac{\tau}{2} \sum_{k=0}^{N-1} \frac{\lambda_n}{1 + \lambda_n \tau}\bigg).
\end{split}
\end{equation*}
The constant $C(1 + \tau)$ is independent of $(t, x) \in Q$, so the conclusion follows.
\end{proof}

\section{Experiments}\label{sec:experiments}

We apply Algorithm \ref{alg:prox} to an options pricing problem under volatility uncertainty, though we do not seek to compare to other algorithms in the literature (e.g., \cite{GH11, ACL+26}). Rather, we want to provide numerical evidence illustrating that Assumptions \ref{assumption:divergent_step_sizes}--\ref{assumption:finite_modulus_of_score} may be stronger than needed, because our experiments depart from the theoretical analysis in three ways: we set $\beta = 0$, whereas the uniform H\"{o}lder estimates in Theorem \ref{theorem:uniform_bounds_value_fctn_entropy} assume that $\beta$ is large enough; the diffusion is completely controlled, violating Assumption \ref{assumption:quantify_vol_controllability}, and $H^n$ is only estimated. We also propose an actor-critic algorithm for implementing Algorithm \ref{alg:prox}, inspired by actor-critic methods from reinforcement learning. It uses only sampled state and reward trajectories, so it does not need knowledge of $r$, $g$, $b$, or $\sigma$.

\subsection{An actor-critic implementation}

We parameterize the potential as a neural network $\Phi^{\theta}$ with parameters $\theta$ from some parameter set $\Theta$, and we write $\pi^\theta$ and $X^\theta$ for the corresponding policy and solution of Equation \ref{eq:unaveraged_SDE}. Each iteration has three steps:

\subsubsection{Critic update} We fit a critic network $v^{\theta_n}_{\psi}$ with parameters $\psi$ from a parameter space $\Psi$ to $v^{\theta_n}$, the value function of $\pi^{\theta_n}$, by finding an approximate solution $\psi_n$ to the minimization problem
\begin{equation}\label{eq:estimate_v_psi_n}
    \min_{\psi \in \Psi} \mathbb{E} \bigg[ \int_0^T \big| v^{\theta_n}_{\psi}(t, X^{\theta_n}_t) - \bar{v}^{\theta_n}_\tau(t, X^{\theta_n}_t) \big|^2 \ dt \bigg],
\end{equation}
where $\bar{v}^{\theta_n}_\tau(t, x)$ is a Monte Carlo estimate of the quantity defined in the second and third lines of Equation \ref{eq:feynman_kac_target}. 

\subsubsection{Estimating the Hamiltonian} To implement the first step of Algorithm \ref{alg:prox}, which is to update from $\Phi^{\theta_n}$ to $\Phi^{\theta_n} + \lambda_n H^{\theta_n}$, we replace $H^{\theta_n}$ with 
\begin{equation}\label{eq:estimate_q_hat_theta}
    \hat{q}^{\theta_n} = (\Delta t)^{-1} \big(e^{-\beta \Delta t}v^{\theta_n}_{\psi_n}(t + \Delta t, X^{\theta_n}_{t + \Delta t}) - v^{\theta_n}_{\psi_n}(t, X^{\theta_n}_t) \big) + r_t(X^{\theta_n}_t, a^{\theta_n}_t)
\end{equation}
where $\Delta t > 0$ is the mesh size for a discretization of $[0, T]$. By It\^{o}'s lemma over the time interval $[t, t + \Delta t)$ and approximating the time integral by its left endpoint, we can show that $\mathbb{E}[\hat{q}^{\theta_n} | X^{\theta_n}_t, a^{\theta_n}_t]$ is approximately $H^{\theta_n}$ plus some $a$-independent terms. 

\subsubsection{Actor update} $\pi^{\theta_{n+1}}$ is the policy with parameters $\theta_{n+1}$, which is an approximate minimizer of
\begin{equation}\label{eq:estimate_theta_n_plus_1}
    \min_{\theta \in \Theta} \mathbb{E}_{X^{\theta_n}, a^{\theta_n}_t \sim \pi^{\theta_n}(\cdot | t, X^{\theta_n}_t)} \bigg[ \int_0^T \bigg| \Phi^\theta(t, X^{\theta_n}_t, a_t) - \frac{\lambda_n(\Phi^{\theta_n}(t, X^{\theta_n}_t, a^{\theta_n}_t) + \hat{q}^{\theta_n})}{1 + \lambda_n \tau} \bigg|^2 dt \bigg].
\end{equation}

\subsubsection{Variance reduction} We assume that we can draw trajectories discretized in time using the explicit Euler scheme for Equation \ref{eq:unaveraged_SDE} started from any $(t, x) \in [0, T] \times \mathbb{R}^d$, and they are driven by independent Brownian motions\footnote{This is similar to the idea of a ``weak simulator" in \cite{JOPZ26}.}. This reduces the variance of the objective in Equation \ref{eq:estimate_theta_n_plus_1}. The variance due to sampling $\pi^{\theta_n}(\cdot | t, X^{\theta_n}_t)$ can be reduced by centering actions around $\mathbb{E}[\pi^{\theta_n}(\cdot | t, X^{\theta_n}_t)]$. 

\begin{algorithm}[htbp]
\caption{An actor-critic proximal gradient method}\label{alg:prox_nn}
\begin{algorithmic}[1]
\Require{Initial policy parameters $\theta_0$, step sizes $\{\lambda_n\}_{n=0}^\infty$}
\For{$n = 0, 1, \ldots$}

\State Compute $\psi_n$ using Equation \ref{eq:estimate_v_psi_n}.

\State Compute $\hat{q}^{\theta_n}$ using Equation \ref{eq:estimate_q_hat_theta}.

\State Compute $\theta_{n+1}$ using Equation \ref{eq:estimate_theta_n_plus_1}.

\EndFor
\end{algorithmic}
\end{algorithm}

\subsection{An application to an uncertain volatility model}
We give a short introduction to the uncertain volatility model (UVM) in options pricing and refer to \cite[Section 2]{ACL+26} for a more in-depth introduction; see also \cite{ALP1995, GH11}. $X^{\alpha}$ is a $d$-dimensional process representing the prices of $d$ assets, where $\alpha$ is a progressively measurable process with respect to the filtration of $W$. $X^\alpha$ solves the SDE
\begin{equation}\label{eq:bsb_sde}
\begin{cases}
    dX^\alpha_t = \beta X^\alpha_t dt + \operatorname{diag}(X^\alpha_t) \alpha_t dW_t & t \in [0, T] \\
    X^\alpha_0 \sim \delta_{x_0},
\end{cases}
\end{equation}
for $x_0 = 100$ and an interest rate $\beta \geq 0$. For $i, j = 1, \ldots, d$, let $\sigma^i_{\text{min}}$, $\sigma^i_{\text{max}}$, $\rho^{ij}_{\text{min}}$, and $\rho^{ij}_{\text{max}}$ satisfy $0 < \sigma^i_{\text{min}} < \sigma^i_{\text{max}} < \infty$ and  $-1 \leq \rho^{ij}_{\text{min}} \leq \rho^{ij}_{\text{max}} \leq 1$. The control process $\alpha$ takes values in the compact set 
\begin{equation}
\begin{split}
    &\mathcal{A} = \bigg\{ A \in \mathbb{R}^{d \times d} \colon A A^T = \operatorname{diag}(\sigma) \rho \operatorname{diag}(\sigma), \sigma \in \prod_{i=1}^d \big[ \sigma^i_{\text{min}}, \sigma^i_{\text{max}} \big], \rho \text{ is positive} \\
    & \qquad \text{semi-definite, } \rho^{ii} = 1, \rho^{ij} \in \big[ \rho^{ij}_{\text{min}}, \rho^{ij}_{\text{max}} \big], \text { for } i, j = 1, ..., d, i \neq j \bigg\}.
\end{split}
\end{equation}
For a payoff $g \in C^0(\mathbb{R}^d)$ with polynomial growth, the optimal value function $v^\ast$ is the unique viscosity solution with polynomial growth of the PDE:
\begin{equation}\label{eq:bsb_pde}
\begin{cases}
    -\partial_t v^\ast = \beta( \langle x, \nabla v^\ast \rangle - v^\ast) + \tfrac{1}{2} \sup_{a \in \mathcal{A}} L(x, \nabla^2 v^\ast, a) & (t, x) \in [0, T) \times \mathbb{R}^d \\
    v^\ast(T, x) = g(x) & x \in \mathbb{R}^d,
\end{cases}
\end{equation}
where $L: \mathbb{R}^d \times \mathbb{R}^{d \times d} \times \mathcal{A} \mapsto \mathbb{R}$ is defined by $L(x, q, a) = \operatorname{tr}(q \operatorname{diag}(x) a a^T \operatorname{diag}(x))$. We want to estimate $v^\ast_0(0, x_0)$, which is the price of the option. We can adapt the UVM to the entropy-regularized control setting by subtracting a KL regularizer from the right-hand side of Equation \ref{eq:bsb_pde} with a temperature parameter $\tau > 0$, and by relaxing the control set to $\mathcal{P}(\mathcal{A})$-valued processes.

\subsection{Implementation details}
Let $K_2 > K_1 > 0$, and denote $s^+ = \max(s, 0)$ for $s \in \mathbb{R}$. Set $g$ to be a geo-call spread:
\begin{equation*}
    g(x) = \bigg( \bigg\{{\prod_{i=1}^d x_i} \bigg\}^{1/d} - K_1 \bigg)^+ - \bigg( \bigg\{ {\prod_{i=1}^d x_i} \bigg\}^{1/d} - K_2 \bigg)^+,
\end{equation*}
though $s^+$ is replaced by the softplus function during training. In our experiments, $d = 2$, $\rho = I_d$, $\beta = 0$, $\sigma_{\text{min}}^i = 0.1$, $\sigma_{\text{max}}^i = 0.2$ for $i  = 1, 2$, $T = 1$, $K_1 = 90$, $K_2 = 110$, and $\Delta t = 1/64$, so that we can identify $\mathcal{A}$ with $[0.1, 0.2]^2$ and $\mu$ is the uniform distribution on $\mathcal{A}$. We run Algorithm \ref{alg:prox_nn} at $\tau_m = 0.05/2^{m-1}$ and $M = 6$ for $N_m$ iterations ($(N_m)_{m=1}^6 = (100, 100, 200, 200, 400, 400)$). $(\theta_{N_m}, \psi_{N_m}) = (\theta^{(m)}, \psi^{(m)})$ is initialized at the parameters $(\theta^{(m-1)}, \psi^{(m-1)})$, with the step-size index restarted at $n = 0$. $\lambda_n$ is as in Equation \ref{eq:experiment_step_size} with $k = 1$ for $n \leq 300$ and $\lambda_n = 0.01$ otherwise. During training, we use a grid sampler with 21 cells per dimension to sample actions.

\subsection{Results}
Write $\pi^{(m)} = \pi^{\theta^{(m)}}$, whose regularized value function (defined as in Equation \ref{eq:feynman_kac_target}) is denoted $v^{(m)}_\tau$. Denote $v^\ast_\tau$ to be the solution of Equation \ref{eq:exp_HJB_pde} with the coefficients of Section \ref{sec:experiments} whose policy is $\pi^\ast_\tau$; if $\tau = 0$, then $v^\ast_0$ solves Equation \ref{eq:bsb_pde}. We run Algorithm \ref{alg:prox_nn} with 9 random seeds. We are interested in $v^\ast_0(0, x_0)$, but Algorithm \ref{alg:prox_nn} cannot be run at $\tau = 0$, so we extrapolate instead. Based on \cite[Theorem 3.6, Corollary 4.7]{TZZ22}, which provides an upper bound of $\mathcal{O}(\tau | \ln \tau|)$ on the rate at which $v^\ast_\tau(0, x_0)$ converges to $v^\ast_0(0, x_0)$, we regress $\hat{V}$ on $\tau$ using the model $\hat{V} = \hat{V}_0 + \hat{C} \tau \ln \tau$ by generalized least squares, where $\hat{V}$ are estimates of $v^{(m)}_\tau(0, x_0)$; the two methods of estimation are described below. The parameters from GLS are in Table \ref{table:gls_parameters}\footnote{The reason that the last row contains N/A is that the entries for $\hat{V}_0$ in the last row are from solving the PDE via an explicit Euler scheme, and so there is no standard error to report.}.

\begin{figure}[htbp]
  \centering
  \label{fig:a}\includegraphics[width=\textwidth]{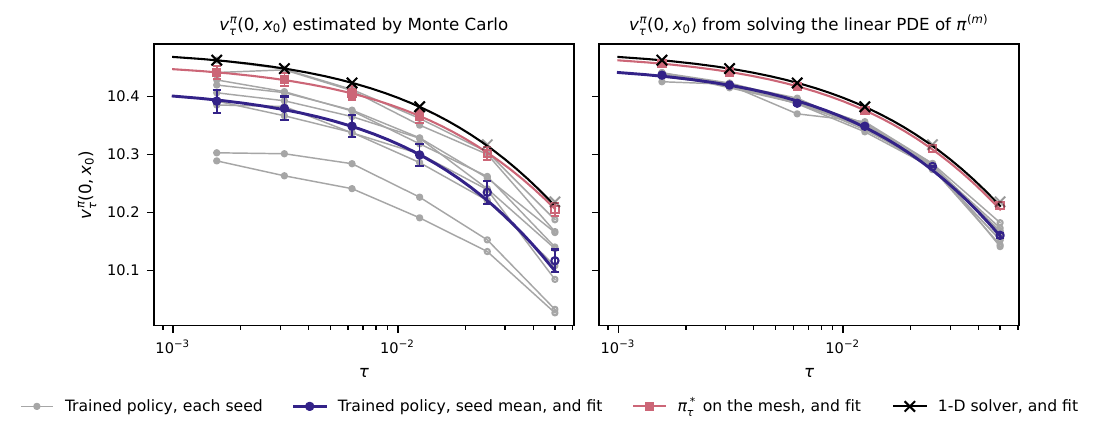}
  \caption{\textbf{Left:} values estimated by Monte Carlo. \textbf{Right:} values computed by solving Equation \ref{eq:lin_pde_policy} with $\pi = \pi^{(m)}$. Hollow points (corresponding to $\tau_1$ and $\tau_2$) are excluded from GLS due to \cite[Theorem 3.6, Corollary 4.7]{TZZ22} being asymptotic results.
\label{fig:regression_taulntau}}
\end{figure} 

In Figure \ref{fig:regression_taulntau}, the gray dots are $v^{(m)}_\tau(0, x_0)$ for each seed, derived from estimating Equation \ref{eq:feynman_kac_target} via Monte Carlo with 20,480 trajectories (left) or by solving the linear PDE in Equation \ref{eq:lin_pde_policy} with $\pi = \pi^{(m)}$ (right). The purple dots are the across-seed means. The black crosses are $v^\ast_{\tau_m}(0, x_0)$, where $v^\ast_{\tau_m}$ comes from solving Equation \ref{eq:bsb_pde} with a KL regularizer at temperature $\tau_m$ by an explicit Euler scheme. The orange dots are $v^\pi_{\tau_m}(0, x_0)$ with $\pi = \pi^\ast_{\tau_m}$ (the policy obtained by plugging $v^\ast_{\tau_m}$ into Equation \ref{eq:optimal_policy_form}), computed in the same ways as the gray dots.

Since both ways that $\hat{V}$ is estimated introduce error (from sampling actions \footnote{Heat plots of $\pi^{(m)}(\cdot | t, X^{\theta^{(m)}}_t)$ indicated that it was almost always nearly a Dirac delta mass, concentrated at the corners of $\mathcal{A}$, which comports with the optimal control being bang-bang when $\tau = 0$. Thus in Figure \ref{fig:regression_taulntau}, to reduce the error from sampling, we refine the grid sampler so it is finer near $\partial \mathcal{A}$. For a more detailed discussion, see Section \ref{supplementary:heat_maps} in the Appendix.} from $\pi$ and then estimating $v^\pi$ instead of directly solving for $v^\pi$, discretizing $[0, T] \times \mathbb{R}^d$, and Monte Carlo on the left), the orange-black gap bounds evaluation error and the purple–orange gap bounds training error. 

To interpret the results of the experiments: the $\hat{V}_0$ of the purple curves would ideally be very close to the $\hat{V}_0$ of the orange curve, since the orange curve comes from solving for $v^\ast_\tau$ by an explicit Euler scheme which is then plugged into Equation \ref{eq:optimal_policy_form}. On the left, the gap between the $\hat{V}_0$ from the orange curve and that of the purple curve is $0.043$, which we hypothesize to be largely due to Monte Carlo estimation. The reason is that on the right plot, where the data is from using an explicit Euler scheme to compute $v^{(m)}_{\tau_m}(0, x_0)$, the gap shrinks to $0.0193$. For reference, the value for $v^\ast_0(0, x_0)$ calculated by \cite{ACL+26} in their experiments with the same parameters is $10.50$. Thus, even the orange-purple gap on the right contains error from training; we leave quantifying this to future work.

\begin{table}[htbp]
\centering
\caption{Estimations of $v^\ast_0(0, x_0)$ from GLS regression vs. an explicit Euler scheme}\label{table:gls_parameters}
\begin{tabular}{lcccc}
    \toprule
    Policy & $\hat{V}_0$ (MC) & SE (MC) & $\hat{V}_0$ (PDE) & SE (PDE)\\
    \midrule
    $\pi = \pi^{(m)}$ (purple) & $10.415$  & $0.0195$ & $10.4547$ & $0.0013$ \\
    Eq. \ref{eq:lin_pde_policy} with $\pi = \pi^\ast_\tau$ (orange) & $10.458$  & $0.0013$ & $10.4740$ & $0.0000$ \\
    Eq. \ref{eq:bsb_pde} for $v = v^\ast_\tau$ (black) & $10.481$ & N/A & $10.481$ & N/A \\
    \bottomrule
\end{tabular}
\end{table}

\bibliographystyle{alpha}
\bibliography{references}

\appendix

\section{Appendix}
\begin{lemma}\label{lemma:rho_pi_equivalent_to_varphi}
Suppose that Assumption \ref{assumption:finite_modulus_of_score} holds and that $T < \infty$. Then, there exists a constant $M_T$ such that for all $(t, x) \in Q$, 
\begin{equation}
    \frac{1}{M_T} p(x) \leq \varphi_T(t, x) \leq M_T p(x).
\end{equation}
\end{lemma}
\begin{proof}
Recalling $\alpha_1$ from Equation \ref{eq:aronson_double_sided_bound}, set $\sigma_t = \sqrt{\alpha_1 t}$ (not to be confused with the diffusion coefficient of Equation \ref{eq:unaveraged_SDE}). For convenience, let $p = p_\xi$. From the definition of $\operatorname{osc}_p$, for any $w \in \mathbb{R}^d$, we can bound $p(s + \sigma_t w)$ from above and below for all $(t, x) \in Q$:
\begin{equation}\label{eq:pre_pointwise_bound_varphi}
    p(x) e^{-\operatorname{osc}_p(\sigma_t |w|))} \leq p(x + \sigma_t w) \leq p(x) e^{\operatorname{osc}_p(\sigma_t |w|))}.
\end{equation}
Denoting $Z = (Z_1, \ldots, Z_d)$ to be a $d$-dimensional standard normal random variable, and recalling the definition of $\varphi_T$ from Equation \ref{eq:lower_bound_on_rho}, we can write $\varphi_T(t, x)$ as $\mathbb{E}[p_\xi(x + \sigma_t Z)]$ via a change of variables. Since $\sigma_t$ is monotone increasing in $t$, we can bound $\varphi_T$ from above and below by taking expectations in Equation \ref{eq:pre_pointwise_bound_varphi}:
\begin{equation*}
    m_T p(x) \leq \varphi_T(t, x) \leq M_T p(x), \text{ for } m_T = \mathbb{E}[e^{-\operatorname{osc}_p (\sigma_T |Z|)}], M_T = \mathbb{E}[e^{\operatorname{osc}_p (\sigma_T |Z|)}].
\end{equation*}
By Jensen's inequality, $m_T \geq 1 / M_T$. By Lemma \ref{supplementary_lemma:bound_modulus_of_continuity_for_score}, 
\begin{equation*}
    M_T = \mathbb{E}\big[ \exp(\operatorname{osc}_p(\sigma_T |Z|)) \big] \leq \mathbb{E} \bigg[\operatorname{osc}_p (s_0) \exp\bigg( 1 + \frac{\sigma_T |Z|}{s_0} \bigg) \bigg].
\end{equation*}
We would be done if we could prove that the RHS of the previous equation is finite. Now, let $c > 0$. Due to symmetry, 
\begin{equation*}
    \mathbb{E}\big[ \exp(c |Z_1|) \big] = \mathbb{E}\big[ \mathbf{1}_{\{Z_1 \geq 0\}} \exp(c Z_1) + \mathbf{1}_{\{Z_1 < 0\}} \exp(-c Z_1) \big] \leq 2 \mathbb{E}\big[ \exp(c Z_1)\big].
\end{equation*}
Since $|Z| \leq \sum_{i=1}^d |Z_i|$ and since each $Z_i$ is i.i.d., we have that
\begin{equation*}
    \mathbb{E}[\exp(c |Z|)] \leq \mathbb{E}[\exp(c |Z_1|)]^d \leq 2^d \mathbb{E}[\exp(c Z_1)]^d.
\end{equation*}
Because of the identity that $\mathbb{E}[\exp(c Z_1)] = \exp(c^2/2)$, setting $c = \sigma_T \operatorname{osc}_p (s_0)/s_0$ shows that $M_T$ is finite.
\end{proof}

\section{Lemmas}
\begin{lemma}\label{supplementary_lemma:performance_difference_lemma}
For any two policies $\pi, \hat{\pi} \in \Pi$ such that $\sup_a \|\pi(a | \cdot)\|_{\alpha/2, \alpha} < \infty$ and $\sup_a \|\hat{\pi}(a | \cdot)\|_{\alpha/2, \alpha} < \infty$, for any $(t, x) \in Q$,
\begin{equation*}\begin{split}
    &(v^{\hat{\pi}} - v^\pi)(t, x) = \mathbb{E} \bigg[ \int_t^T e^{-\beta (s - t)} \bigg\{ \int_\mathcal{A} \bigg( H^{\hat{\pi}}(s, \tilde{X}^\pi_s, a_s) - \tau \ln \frac{d\hat{\pi}}{d\mu}(a_s | s, \tilde{X}^\pi_s) \bigg) \\
    & \qquad \qquad (\hat{\pi} - \pi)(da_s | s, \tilde{X}^\pi_s)+ \tau D_{KL}(\pi \| \hat{\pi})(s, \tilde{X}^\pi_s)\bigg\} \ ds \bigg| \tilde{X}^\pi_t = x \bigg].
\end{split}\end{equation*}
\end{lemma}
\begin{proof}
The PDE that $v^\pi$ satisfies in the classical sense are
\begin{equation*}
\begin{cases}
    -\partial_t v^\pi = \tilde{r}^\pi - \tau \mathcal{H}(\pi) + \langle \tilde{b}^\pi, \nabla v^\pi \rangle + \frac{1}{2}\operatorname{tr}(\tilde{\Sigma}^\pi \nabla^2 v^\pi) - \beta v^\pi & t \in [0, T] \\ 
    v^\pi(T, \cdot) = g,
\end{cases}
\end{equation*}
due to Lemma \ref{lemma:holder_regularity_of_policy_b_sigma_r_entropy}; similarly for $v^{\hat{\pi}}$. If $T = \infty$, then there is no terminal condition and there is no term of $\partial_t v^\pi$. Therefore, the function $w = v^{\hat{\pi}} - v^\pi$ satisfies the PDE
\begin{equation*}
\begin{cases}
    -\partial_t w = \tilde{\mathcal{L}}^\pi_t w - \beta w + (\tilde{\mathcal{L}}^{\hat{\pi}}_t - \tilde{\mathcal{L}}^\pi_t)v^{\hat{\pi}} + \tilde{r}^{\hat{\pi}} - \tilde{r}^\pi - \tau(\mathcal{H}(\hat{\pi}) - \mathcal{H}(\pi)) \\
    w(T, \cdot) = 0.
\end{cases}
\end{equation*}
By the Feynman-Kac formula, we can express $w$ as:
\begin{equation}\label{eq:FK_rep_of_w_PD_lemma}
    w(t, x) = \mathbb{E}_x \bigg[ \int_t^T e^{-\beta (s - t)} \bigg\{ (\tilde{\mathcal{L}}^{\hat{\pi}} - \tilde{\mathcal{L}}^\pi)v^{\hat{\pi}} + \tilde{r}^{\hat{\pi}} - r^\pi - \tau \big( \mathcal{H}(\hat{\pi}) - \mathcal{H}(\pi) \big) \bigg\} \ ds \bigg],
\end{equation}
where the integrand is evaluated at $(s, \tilde{X}^\pi_s)$. Observe that for all $(s, x) \in Q$,
\begin{equation*}
\begin{split}
    &(\tilde{\mathcal{L}}^{\hat{\pi}}_s - \tilde{\mathcal{L}}^\pi_s)v^{\hat{\pi}}(s, x) + \tilde{r}^{\hat{\pi}}_s(x) - r^\pi_s(x) = \int_\mathcal{A} H^{\hat{\pi}}(s, x, a) (\hat{\pi} - \pi)(da_s | s, x) \\
    &\mathcal{H}(\pi_s(x)) - \mathcal{H}(\hat{\pi}_s(x)) = D_{KL}(\pi \| \hat{\pi})(s, x) - \int_\mathcal{A} \ln\bigg( \frac{d\hat{\pi}}{d\mu}(a | s, x) \bigg)(\hat{\pi} - \pi)(da | s, x)
\end{split}
\end{equation*}
To conclude, we substitute the above equalities into Equation \ref{eq:FK_rep_of_w_PD_lemma}. 
\end{proof}

\begin{lemma}\label{supplementary_lemma:limit_of_policies_is_holder}
Let $\{\pi^n\} \subseteq \Pi$. Suppose that Assumption \ref{assumption:action_space_ref_measure} holds, and suppose that $\{\pi^n\}$ satisfies
\begin{equation}
    \sup_{n \in \mathbb{N}} \bigg\{ \sup_{a \in \mathcal{A}} \|\pi^n(a | \cdot)\|_{\alpha/2, \alpha} \bigg\} < \infty.
\end{equation}
Assume that for all compact sets $\mathcal{K} \subseteq Q$, there exists a modulus of continuity $\omega_{\mathcal{K}}: [0, \infty) \mapsto [0, \infty)$ such that for all $a, a^\prime \in \mathcal{A}$,
\begin{equation}
    \sup_n \|\pi^n(a | \cdot) - \pi^n(a^\prime | \cdot)\|_{C^0(\mathcal{K})} \leq \omega_\mathcal{K} \big( d_\mathcal{A}(a, a^\prime) \big),
\end{equation}
$C^0(\mathcal{K})$ being the supremum norm over $\mathcal{K}$. Then, there exists some $\pi: Q \times \mathcal{A} \mapsto \mathbb{R}^+$ and a subsequence $\{n_k\}$ such that:
\begin{equation}
    \sup_{a \in \mathcal{A}} \|\pi(a | \cdot)\|_{\alpha/2, \alpha} < \infty \text{ and } \sup_{a \in \mathcal{A}} \|\pi^{n_k}(a | \cdot) - \pi(a | \cdot)\|_{\alpha/2, \alpha} \rightarrow 0.
\end{equation} 
\end{lemma}
\begin{proof}
For each $a \in \mathcal{A}$, because $C_a = \sup_n \|\pi^n(a | \cdot)\|_{\alpha/2, \alpha} < \infty$ (indeed, setting $C$ to be $\sup_a C_a$, we can see that $C$ is also finite), there exists a subsequence $\{n_k(a)\}_k$ such that
\begin{equation*}
    \lim_{k, j \rightarrow \infty} \big| \pi^{n_k(a)}(a | t, x) - \pi^{n_j(a)}(a | t, x) \big| = 0,
\end{equation*}
uniformly on compact sets in $(t, x) \in Q$, by Arzel\`{a}-Ascoli (and so uniformly on $\mathcal{K}$). Let $\varepsilon > 0$, and let $\delta > 0$ satisfy: for all $a, a^\prime \in \mathcal{A}$ such that $d_\mathcal{A}(a, a^\prime) < \delta$, $\omega_\mathcal{K}(d_\mathcal{A}(a, a^\prime)) < \varepsilon$. 

\quad Because $\mathcal{A}$ is compact, there exists some $m \in \mathbb{N}$ and $a_1, \ldots, a_m \in \mathcal{A}$ such that $\mathcal{A} \subseteq \bigcup_{l=1}^m B_\delta(a_l)$. For each $l = 1, \ldots, m$, the collection of functions $\{\pi^{n_k(a_l)}(a_l | \cdot)\}_k$ has a limit with respect to the topology of uniform convergence on compacts in $C^{\alpha/2, \alpha}(Q)$, denoted $\pi_{a_l}: Q \mapsto \mathbb{R}^+$, and $\|\pi_{a_l}\|_{\alpha/2, \alpha} \leq C_{a_l} \leq C$. 

\quad For any $a \in \mathcal{A}$, there exists some $l = 1, \ldots, m$ such that $d_\mathcal{A}(a, a_l) < \delta$, and therefore, for any $(t, x) \in \mathcal{K}$,
\begin{equation*}
\begin{split}
    &\big| \pi^{n_k(a_l)}(a | t, x) - \pi^{n_j(a_l)}(a | t, x) \big| \leq \big| \pi^{n_k(a_l)}(a | t, x) - \pi^{n_k(a_l)}(a_l | t, x) \big| \\
    & \qquad \qquad + \big| \pi^{n_k(a_l)}(a_l | t, x) - \pi^{n_j(a_l)}(a_l | t, x) \big| + \big| \pi^{n_j(a_l)}(a_l | t, x) - \pi^{n_j(a_l)}(a | t, x) \big| \\
    & \qquad \leq \big| \pi^{n_k(a_l)}(a_l | t, x) - \pi^{n_j(a_l)}(a_l | t, x) \big| + 2 \omega_\mathcal{K}(d_\mathcal{A}(a, a^\prime)).
\end{split}
\end{equation*}
Thus, the sequence $\{\pi^{n_k(a_l)}(a | t, x)\}_k$ has a limit in $\mathbb{R}$, which we will denote by $\pi_a(t, x)$. In other words, $a \mapsto \pi_a(t, x)$ is well-defined.

\quad Now, we want to check the continuity of $\pi$ on $Q$. For $n_k(a_l) = n_k$, and $(t, x), (s, y) \in \mathcal{K}$,
\begin{equation*}
\begin{split}
    &\big| \pi(a | t, x) - \pi(a | s, y) \big| \leq \big| \pi(a | t, x) - \pi^{n_k}(a | t, x) \big| \\
    & \qquad \qquad + \big| \pi^{n_k}(a | t, x) - \pi^{n_k}(a_l | s, y) \big| + \big| \pi^{n_k}(a_l | s, y) - \pi^{n_k}(a_l | s, y) \big| \\ 
    & \qquad \qquad + \big| \pi^{n_k}(a_l | s, y) - \pi^{n_k}(a | s, y) \big| + \big| \pi^{n_k}(a | s, y) - \pi(a | s, y) \big| \\
    & \qquad \leq \big\{ \big| \pi(a | t, x) - \pi^{n_k}(a | t, x) \big| + \big| \pi^{n_k}(a | s, y) - \pi(a | s, y) \big|\big\} \\
    & \qquad \qquad + 2 \omega_\mathcal{K}(d_\mathcal{K}(a, a_l)) + [ \pi^{n_k}(a_l | \cdot) ]_{\alpha/2, \alpha} d_\alpha(t, s, x, y)
\end{split}
\end{equation*}
As $k \rightarrow \infty$, the term in brackets converges to $0$, and $[ \pi^{n_k}(a_l | \cdot) ]_{\alpha/2, \alpha} \rightarrow  [ \pi(a_l | \cdot) ]_{\alpha/2, \alpha} \leq C_{a_l}$. Since $\omega_\mathcal{K}(d_\mathcal{A}(a, a_l)) < \varepsilon$, we obtain that for all $a \in \mathcal{A}$, $[\pi(a | \cdot) ]_{\alpha/2, \alpha} \leq C$. Following the same argument, we can also conclude that $\|\pi\|_\infty$ is also at most $C$ and we also obtain the claimed convergence result. Therefore, $\sup_a \|\pi(a | \cdot)\|_{\alpha/2, \alpha} \leq C$. Finally, the existence of the subsequence $n_k$ is obtained by a diagonalization argument over $n_k(a_1), \ldots, n_k(a_m)$ and taking the union over $B_\delta(a_1), \ldots, B_\delta(a_m)$ to cover $\mathcal{A}$.
\end{proof}

\begin{lemma}\label{supplementary_lemma:rm_step_sizes}
Let $d_n = \sqrt{n} - \sqrt{n-1}$, and let $\{\lambda_n\}_{n=0}^\infty$ be bounded from above. Let $w_k: \mathbb{N} \mapsto (0, \infty)$ be functions such that a) $w_k(n) \leq \lambda / d_n$ b) $\sum_n w_k(n) / \sqrt{n} = \infty$ and $\sum_n w_k(n)^2 / n < \infty$ c) $w_k(n) \rightarrow 1$ as $k \rightarrow \infty$ for each $n$. For all $k, n \in \mathbb{N}$, set $\lambda_n^{(k)} = d_n w_k(n)$. Then, for all $k \in \mathbb{N}$, $\{\lambda^{(k)}_n\}_{n=0}^\infty$ satisfies Assumptions \ref{assumption:divergent_step_sizes} and \ref{assumption:square_summable_step_sizes}. Moreover, with $N \in \mathbb{N}$ fixed, $S^{(k)}_N \rightarrow \sqrt{N}$ as $k \rightarrow \infty$. 
\end{lemma}
\begin{proof}
Define $w_k(n)$ to be $\lambda_n^{(k)} / d_n$. Then, $\sum_n \lambda_n^{(k)} = \infty$ and $\sum_n (\lambda_n^{(k)})^2 < \infty$. With the convention that $S^{(k)}_{-1} = 0$, write $\lambda_n^{(k)} = S_n^{(k)} - S_{n-1}^{(k)}$. Due to condition (c), with $N \in \mathbb{N}$ fixed, $S^{(k)}_N = \sum_{n=0}^N d_n w_k(n)$ converges to $\sum_{n=0}^N d_n = \sqrt{N}$ as $k \rightarrow \infty$.
\end{proof}

\begin{lemma}\label{supplementary_lemma:bound_modulus_of_continuity_for_score}
Recall the definition of $\operatorname{osc}_f$ from Assumption \ref{assumption:finite_modulus_of_score} for a function $f: \mathbb{R}^d \mapsto (0, \infty)$. Under Assumption \ref{assumption:finite_modulus_of_score}, for all $s > 0$,
\begin{equation}
    \operatorname{osc}_f (s) \leq \operatorname{osc}_f(s_0) \bigg(1 + \frac{s}{s_0} \bigg).
\end{equation}
\end{lemma}
\begin{proof}
Let $s_1, s_2 > 0$, and suppose $x, y \in \mathbb{R}^d$ satisfy $|x - y| \leq s_1 + s_2$. Let $\theta = s_1 / (s_1 + s_2)$ and $w = x + \theta(y - x)$. Then, it can be calculated that
\begin{equation}
    \big| \ln f(x) - \ln f(y) \big| \leq \operatorname{osc}_f (s_1) + \operatorname{osc}_f (s_2),
\end{equation}
which implies that $\operatorname{osc}_f(s_1 + s_2) \leq \operatorname{osc}_f(s_1) + \operatorname{osc}_f(s_2)$. Therefore, for all $k \in \mathbb{N}$ and $s > 0$, $\operatorname{osc}_f(k s) \leq k \operatorname{osc}_f(s)$, implying that
\begin{equation}
    \operatorname{osc}_f(s) \leq \bigg \lceil \frac{s}{s_0} \bigg \rceil \operatorname{osc}_f(s_0) \leq \bigg( 1 + \frac{s}{s_0} \bigg) \operatorname{osc}_f(s_0).
\end{equation}
\end{proof}

\section{Deferred proofs}

\subsection{Proof of Lemma \ref{lemma:holder_regularity_of_policy_b_sigma_r_entropy}}\label{supplementary_proof:lemma_holder_regularity_of_policy_b_sigma_r_entropy}

The proof of this lemma follows \cite[Lemma 2.2]{TWZ25}, but we found it useful to be more explicit about the dependencies of our bounds.

\textit{Step 1:} We first prove that $\sup_a \|\pi(a | \cdot)\|_{\alpha/2, \alpha} < \infty$. Note that 
\begin{equation}\label{eq:bound_on_Holder_norm_of_pi}
\begin{split}
    & \pi(a | t, x) - \pi(a | s, y) = \frac{Z(s, y) - Z(t, x)}{Z(s, y)} \cdot \frac{\exp(\psi(t, x, a))}{Z(t, x)} \\
    & \qquad \qquad + \frac{\exp(\psi(t, x, a)) - \exp(\psi(s, y, a))}{Z(s, y)}
\end{split}
\end{equation}
We handle each term in order. Firstly, by the mean value theorem applied to $e^x$,
\begin{equation*}\begin{split}
    &Z(s, y) - Z(t, x) = \int_\mathcal{A} \big( \exp(\psi(t, x, a^\prime)) - \exp(\psi(s, y, a^\prime))\big) \mu(da^\prime) \\
    & \qquad \leq \int_\mathcal{A} \exp\big( \max\{\psi(t, x, a^\prime)), \psi(s, y, a^\prime) \}\big) \big|\psi(t, x, a^\prime) - \psi(s, y, a^\prime)\big| \mu(da^\prime) \\
    & \qquad \leq \exp (\|\psi\|_\infty) \sup_a [\psi(\cdot, a)]_{\alpha/2, \alpha}d_\alpha(t, s, x, y).
\end{split}\end{equation*}
Secondly, $Z(s, y)$ can be bounded below by $\exp(-\|\psi\|_\infty)$. $\pi(a | t, x)$ can be bounded similarly, because $\pi(a | t, x) \leq \exp(2\|\psi\|_\infty)$. 

To bound the second term in Equation \ref{eq:bound_on_Holder_norm_of_pi}, we can write:
\begin{equation*}
    \frac{\big|\exp(\psi(t, x, a)) - \exp(\psi(s, y, a))\big|}{Z(s, y)} \leq \exp(2\|\psi\|_\infty) \sup_{a \in \mathcal{A}} [\psi(\cdot, a)]_{\alpha/2, \alpha} d_\alpha(t, s, x, y).
\end{equation*}
Taking absolute values and substituting the previous two equations into Equation \eqref{eq:bound_on_Holder_norm_of_pi}, we can bound the $\alpha$-H\"{o}lder seminorm and norm of $\pi(a | \cdot)$:
\begin{equation*}
\begin{split}
    &\sup_a [\pi(a | \cdot)]_{\alpha/2, \alpha} \leq 2 \exp(2 \|\psi\|_\infty) \sup_a [\psi(\cdot, a)]_{\alpha/2, \alpha} \\
    &\sup_{a} \|\pi(a | \cdot)\|_{\alpha/2, \alpha} \leq \exp(2 \|\psi\|_\infty) \big(2 \sup_a [\psi(\cdot, a)]_{\alpha/2, \alpha} + 1\big).
\end{split}
\end{equation*}

\textit{Step 2:} Now, we prove that $\tilde{r}^\pi$, $\tilde{b}^\pi$, and $\tilde{\Sigma}^\pi$ belong to $C^{\alpha/2, \alpha}(Q)$. Because the proofs for $\tilde{b}^\pi$ and $\tilde{\Sigma}^\pi$ are the same as the one for $\tilde{r}^\pi$, we omit themaa.
\begin{equation*}
\begin{split}
    &\big|\tilde{r}(t, \pi_t(x)) - \tilde{r}(s, \pi_s(y))\big| \leq \int_\mathcal{A} \big| r(t, x, a) - r(s, y, a)\big| \pi(a | t, x) \mu(da) \\
    & \qquad \qquad + \int_\mathcal{A} \big|r(s, y, a)\big| \cdot \big| \pi(a | t, x) - \pi(a | s, y) \big| \mu(da) \\
    & \qquad \leq \bigg(\sup_a [r(\cdot, a)]_{\alpha/2, \alpha} + \|r\|_\infty \sup_a [\pi(a | \cdot)]_{\alpha/2, \alpha} \bigg)d_\alpha(t, s, x, y).
\end{split}
\end{equation*}
It follows that
\begin{equation*}
    \|\tilde{r}^\pi\|_{\alpha/2, \alpha} \leq \sup_a \|r(\cdot, a)\|_{\alpha/2, \alpha} + \|r\|_\infty \sup_a [\pi(a | \cdot)]_{\alpha/2, \alpha}.
\end{equation*}
In summary,
\begin{equation*}
    \|\tilde{r}^\pi\|_{\alpha/2, \alpha} + \|\tilde{b}^\pi\|_{\alpha/2, \alpha} + \|\tilde{\Sigma}^\pi\|_{\alpha/2, \alpha} \leq C_0 \bigg( 1 + \sup_a [\pi(a | \cdot)]_{\alpha/2, \alpha} \bigg).
\end{equation*}

\textit{Step 3:} Now we prove that $(t, x) \mapsto \mathcal{H}(\pi_t(x))$ has a finite $C^{\alpha/2, \alpha}(Q)$ norm.
\begin{equation}\label{eq:bound_on_Holder_norm_of_entropy}
\begin{split}
    &\big| \mathcal{H}(\pi(\cdot | t, x)) - \mathcal{H}(\pi(\cdot | s, y)) \big| \leq \int_\mathcal{A} \bigg\{ \pi(a | t, x) \big| \ln(\pi(a | t, x)) - \ln(\pi(a | s, y))\big| \\
    & \qquad \qquad + |\ln(\pi(a | s, y))| \cdot |\pi(a | t, x) - \pi(a | s, y)| \bigg\}\mu(da) \\
    & \qquad\leq \sup_a \bigg\{ \big| \ln(\pi(a | t, x)) - \ln(\pi(a | s, y))\big| \bigg\} \int_\mathcal{A} \pi(a | t, x) \mu(da) \\
    & \qquad \qquad + \sup_a \bigg\{ \big|\ln(\pi(a | s, y)) \big|\bigg\} \int_\mathcal{A} \big| \pi(a | t, x) - \pi(a | s, y) \big| \mu(da).
\end{split}
\end{equation}
The integral over $\mathcal{A}$ equals $1$ since $\pi$ is a probability distribution. The first term of Equation \eqref{eq:bound_on_Holder_norm_of_entropy} can be controlled as follows:
\begin{equation}\label{eq:bound_on_Holder_norm_of_entropy_term1}\begin{split}
    &\big| \ln(\pi(a | t, x)) - \ln(\pi(a | s, y))\big| = \bigg|\psi(t, x, a) - \psi(s, y, a) - \ln\bigg( \frac{Z(t, x)}{Z(s, y)}\bigg)\bigg| \\
    & \qquad \leq \bigg| \ln \bigg( \int_\mathcal{A} \exp\big( \psi(t, x, a^\prime) - \psi(s, y, a^\prime)\big) \pi(a^\prime | s, y)\mu(da^\prime) \bigg) \bigg| \\
    & \qquad \qquad + \sup_a [\psi(\cdot, a)]_{\alpha/2, \alpha}d_\alpha(t, s, x, y) \\
    & \qquad \leq 2 \sup_a [\psi(\cdot, a)]_{\alpha/2, \alpha} d_\alpha(t, s, x, y).
\end{split}\end{equation}

The second term in Equation \eqref{eq:bound_on_Holder_norm_of_entropy} can be simplified using Step 1: assuming without loss of generality that $\pi(a | s, y) \geq \pi(a | t, x)$ and that $d_\alpha(t, s, x, y) \leq 1$, 
\begin{equation}\label{eq:bound_on_Holder_norm_of_entropy_term2}
\begin{split}
    &\frac{\pi(a | s, y)}{\pi(a | t, x)} - 1 = \frac{\exp(\psi(s, y, a)) \cdot \int_\mathcal{A} \exp(\psi(t, x, a^\prime) \mu(da^\prime)}{\int_\mathcal{A} \exp(\psi(s, y, a^\prime) \mu(da^\prime)\cdot \exp(\psi(t, x, a))} - 1 \\
    &\quad = \exp(\psi(s, y, a) - \psi(t, x, a)))
    \\
    & \qquad \qquad \cdot \frac{\int_\mathcal{A} \exp(\psi(t, x, a^\prime) - \psi(s, y, a^\prime)) \exp(\psi(s, y, a^\prime))\mu(da^\prime)}{\int_\mathcal{A} \exp(\psi(s, y, a^\prime) \mu(da^\prime)} - 1 \\
    & \quad \leq \exp\bigg( 2 \sup_{a^\prime} [\psi(\cdot, a^\prime)]_{\alpha/2, \alpha} d_\alpha(t, s, x, y)\bigg) \int_\mathcal{A} \pi(a^\prime | s, y) \mu(da^\prime) - 1 \\
    & \quad \leq \exp\bigg(2 \sup_a [\psi(\cdot, a)]_{\alpha/2, \alpha} \bigg) 2 \sup_a [\psi(\cdot, a)]_{\alpha/2, \alpha} d_\alpha(t, s, x, y)
\end{split}
\end{equation}
where we used the fact that $\pi$ is a probability distribution as well as the mean value theorem in the second inequality. Since $\sup_a |\ln \pi| \leq 2 \|\psi\|_\infty$, substituting Equations \ref{eq:bound_on_Holder_norm_of_entropy_term1} and \ref{eq:bound_on_Holder_norm_of_entropy_term2} into Equation \ref{eq:bound_on_Holder_norm_of_entropy}, we can show that:
\begin{equation*}
    [\mathcal{H}(\pi)]_{\alpha/2, \alpha} \leq 2 \sup_a [\psi(\cdot, a)]_{\alpha/2, \alpha} \big(2 \|\psi\|_\infty + 1\big)\exp \bigg( 2 \sup_a [\psi(\cdot, a)]_{\alpha/2, \alpha} \bigg).
\end{equation*}
Because $\sup_a \|\ln \pi(a \cdot) \|_\infty \leq 2 \|\psi\|_\infty$, we know that $\|\mathcal{H}(\pi)\|_\infty \leq 2 \|\psi\|_\infty$. Therefore, for some constant $c \geq 1$ independent of $\psi$, 
\begin{equation*}
    \|\mathcal{H}(\pi)\|_{\alpha/2, \alpha} \leq c \exp \bigg( c \sup_a \|\psi(\cdot, a)\|_{\alpha/2, \alpha}\bigg)
\end{equation*}

\subsection{Proof of Lemma \ref{lemma:holder_estimates_value_scale_discount}}\label{supplementary:holder_estimates_value_scale_discount}

\begin{proof}
As in \cite[Lemma 2.1]{TWZ25}, the proof is by parabolic dilations. However, because \cite[Lemma 2.1]{TWZ25} is for elliptic equations, we found it useful to prove an analogous result for parabolic PDEs as well.

Define $v_\beta(t, x) = v(t\beta^{-1}, x \beta^{-\frac{1}{2}})$; $\tilde{r}_\beta$, $g_\beta$, $\tilde{b}_\beta$, and $\tilde{\Sigma}_\beta$ are defined similarly. Then $v_\beta$ satisfies the following PDE in the classical sense:
\begin{equation*}
\begin{cases}
    -\partial_t v_\beta = \beta^{-1} \tilde{r} + \langle \beta^{-\frac{1}{2}} \tilde{b}_\beta, \nabla v_\beta \rangle + \frac{1}{2}\operatorname{tr}(\tilde{\Sigma}_\beta \nabla^2 v_\beta) - v_\beta & (t, x) \in [0, \beta T) \times \mathbb{R}^d \\ 
    v_\beta(T, x) = g_\beta(x) &x \in \mathbb{R}^d.
\end{cases}
\end{equation*}
The H\"older seminorm of $\tilde{r}_\beta$ is $[\tilde{r}_\beta]_{\alpha/2, \alpha} = \beta^{-\alpha/2} [\tilde{r}]_{\alpha/2, \alpha}$; the same equation holds for $\tilde{r}$ replaced by $\tilde{b}$ or $\tilde{\Sigma}$. From \cite[Theorem 9.2.3]{Krylov_Holder_lectures}, we know that the PDE above is well-posed in the classical sense, and its solution $v_\beta$ satisfies the desired $C^{1+\alpha/2, 2+\alpha}$ estimate. Moreover, we can use the same constant $C$ for $v_1$ and $v_\beta$ (for $\beta \geq 1$) since the H\"older norms of $\tilde{r}_\beta$, $\tilde{b}_\beta$, and $\tilde{\Sigma}_\beta$ are decreasing for $\beta \in [1, \infty)$, and $C$ is non-decreasing as a function of $\|\tilde{b}_\beta\|_{\alpha/2, \alpha}$ and $\|\tilde{\Sigma}_\beta\|_{\alpha/2, \alpha}$. Finally, because $\beta \mapsto \|g_\beta\|_{2 + \alpha}$ is decreasing when $\beta \in [1, \infty)$, we obtain the conclusion.
\end{proof}

\subsection{Proof of Corollary \ref{corollary:uniqueness_of_holder_limit}}\label{supplementary:proof_of_val_fctn_convergence}
\begin{proof}
Recall that for all $(t, x) \in Q$, $v^n(t, x) \leq v^{n+1}(t, x)$ by Lemma \ref{lemma:ascent_lemma}. Because $v^\ast$ is finite for $\varphi_T$-a.e. $(t, x)$ (which can be seen by the Feynman-Kac formula and using the definition of $C_0$), the pointwise limit $\tilde{v}(t, x) = \lim_n v^n(t, x)$ exists. On the other hand, by Arzel\`{a}-Ascoli, there exists some $\bar{v} \in C^{1+\alpha/2, 2+\alpha}(Q)$ and a subsequence $\{n_k\}$ such that $v^{n_k} \rightarrow \bar{v}$ in $C^{1+\alpha/2, 2+\alpha}(Q)$. It follows that $\tilde{v}(t, x) = \bar{v}(t, x)$ for every $(t, x)$. For convenience, we use $v$ to refer to $\tilde{v} = \bar{v}$.

We now want to show that $v^n \rightarrow v$ in $C^{1+\alpha/2, 2+\alpha}(Q)$. Let $\{m_j\}_j \subseteq \mathbb{N}$ be an arbitrary subsequence. By Arzel\`{a}-Ascoli, there exists a subsequence $\{m_{j_l}\}_l$ and a function $w \in C^{1+\alpha/2, 2+\alpha}(Q)$ such that $v^{m_{j_l}} \rightarrow w$ in $C^{1+\alpha/2, 2+\alpha}(Q)$. But because $v^n$ converges pointwise to $v$, we must have that $v = w$ pointwise. By a double subsequence argument\footnote{Namely, let $X$ be a metric space, let $\{x_n\}_n$ be a sequence, and let $x \in X$. If for any subsequence $\{x^{m_j}\}$, there exists a sub-subsequence $\{m_{j_l}\}_l$ such that $x^{m_{j_l}} \rightarrow x$, then $x_n \rightarrow x$.}, the entire sequence $v^n$ converges to $v$ in $C^{1+\alpha/2, 2+\alpha}(Q)$.
\end{proof}

\section{Experiments}\label{supplementary:heat_maps}

In general, $\rho$ is any positive semi-definite matrix with unit diagonal, whose off-diagonal entries can be sampled uniformly from $[\rho^{ij}_{\text{min}}, \rho^{ij}_{\text{max}}]$. $\rho$ can be enforced to be positive semidefinite by a Cholesky decomposition, since if the Cholesky decomposition fails, then we can sample a matrix again, accepting it only if the Cholesky decomposition succeeds.

A grid sampler samples from $\pi^{(m)}$ by representing it as a uniform distribution on each cell. To be more specific, let $\mathcal{A}$ be partitioned into cells $C_k$. A grid sampler approximates sampling from $\pi^{(m)}$ by sampling from $\hat{\pi}^{(m)}$, which is defined by
\begin{equation*}
    \frac{d\hat{\pi}^{(m)}}{d\mu}(a | t, x) = w_k\frac{\mathbf 1_{a \in C_k}}{\operatorname{Lebesgue}(C_k)}.
\end{equation*}
where $w_k$ is the weight associated with $C_k$ such that $\sum_k w_k = 1$. In our experiments, it is taken as the value of the density at the left-most and bottom-most vertex of $C_k$, after normalization. Thus, even if $\pi^{(m)}$ puts all of its mass on a single point, the grid sampler can only approximate $\pi^{(m)}$ by a uniform distribution on the cell that $\pi^{(m)}$ puts most of its mass. 

Our solution was to map the $x$ and $y$ coordinates of the vertices of each cell through $\sin(\frac{\pi}{2}\cdot)$, which causes cells to be finer near $\partial \mathcal{A}$. While the cells in $\mathring{\mathcal{A}}$ are coarser after applying $\sin(\frac{\pi}{2}\cdot)$, we believe that this does relatively little harm, because $\pi^{(m)}$ is close to $0$ on $\mathring{\mathcal{A}}$.

\begin{figure}[htbp]
  \centering
  \label{fig:b}\includegraphics[width=1\linewidth]{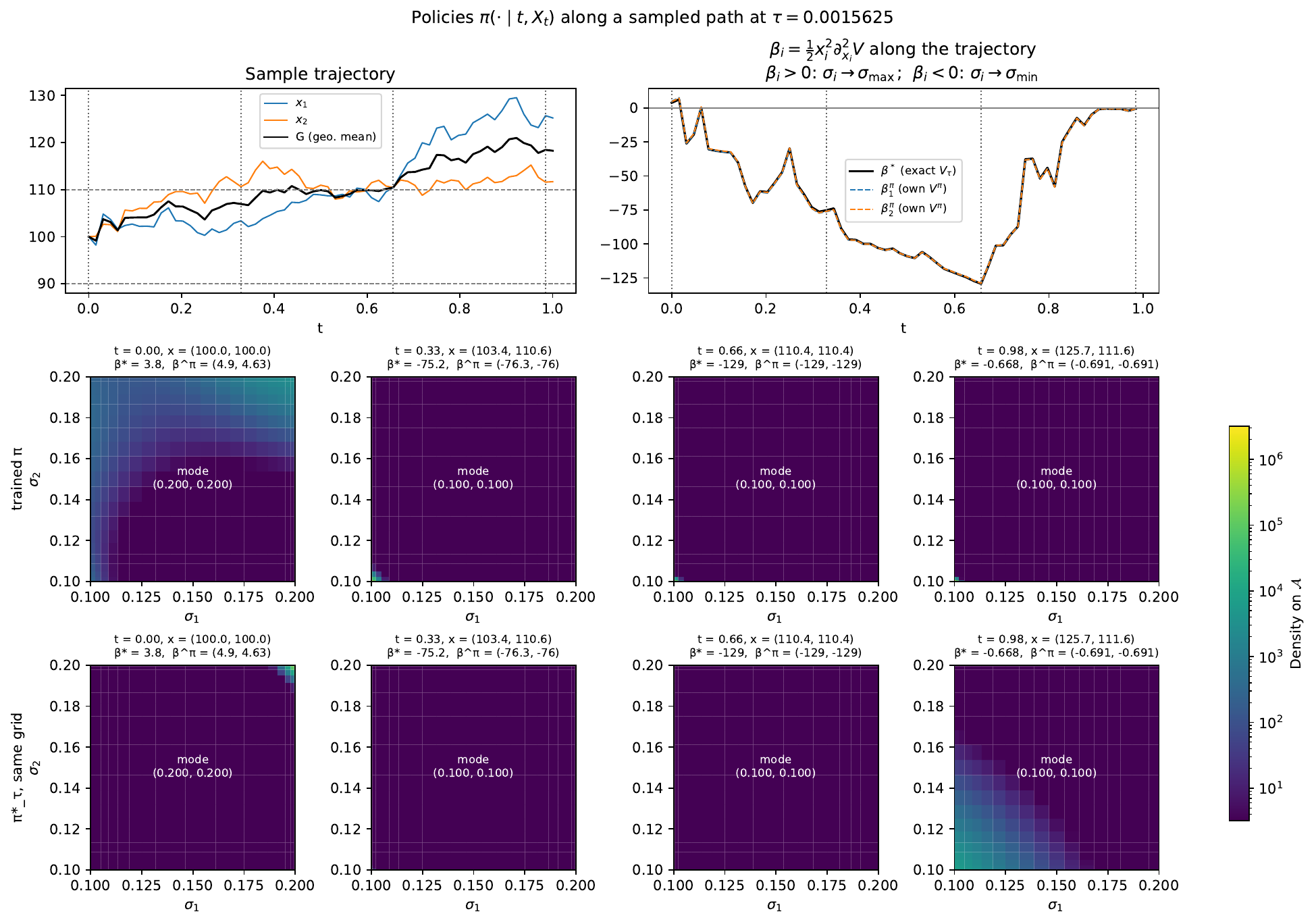}
  \caption{The top row of the figure shows a heat map of the policy $\pi^{(M)}$ along $4$ uniformly distributed time points in $[0, 1]$. The bottom row replaces $\pi^{(M)}$ with $\pi^\ast_{\tau_M}$.
\label{fig:heat_map}}
\end{figure} 

The strike prices $K_1 = 90$ and $K_2 = 110$ are shown in dashed horizontal lines, and dotted vertical lines indicate the times at which the policy is plotted. In the first row of Figure \ref{fig:heat_map} is the second-order term of Equation \ref{eq:bsb_pde}. $\beta^\ast$ is from the PDE solver's computation of $v^\ast_{\tau_M}$, computed by central differences. From \cite{GH11}, the optimal control is bang-bang if $\tau = 0$, depending on the sign of $\nabla^2 v^\ast$.

The middle row shows the heat map of the trained policy's density on $\mathcal{A}$. The bottom row is the same but for $\pi^\ast_{\tau_M}$ as computed by the PDE solver.

The text in each of the plots is where the density achieves its maximum.

\end{document}